\documentclass{amsart}
\usepackage{amsmath,amsthm,amsfonts,amssymb,xcolor}
\usepackage{enumitem,needspace,mathrsfs}
\usepackage[bookmarksnumbered,colorlinks,linkcolor=blue,citecolor=blue,urlcolor=black]{hyperref}
\makeatletter
\@namedef{subjclassname@2020}{\textup{2020} Mathematics Subject Classification}
\makeatother

\newtheorem{thm}{Theorem}[section]
\newtheorem{lem}{Lemma}[section]
\newtheorem{prop}{Proposition}[section]
\newtheorem{cor}{Corollary}[section]
\theoremstyle{definition}
\newtheorem{dfn}{Definition}[section]
\theoremstyle{remark}
\newtheorem{rem}{Remark}[section]
\numberwithin{equation}{section}
\DeclareMathOperator{\Var}{Var}
\DeclareMathOperator{\osc}{osc}
\DeclareMathOperator{\diam}{diam}
\newcommand{\M}{\widetilde M_{\alpha,G}}
\newcommand{\C}{\mathcal C}
\newcommand{\R}{\mathbb R}
\newcommand{\1}{\mathbf 1}
\allowdisplaybreaks[1]
\hypersetup{pdftitle={Variational Estimates for the Uncentered Fractional Maximal Operator on Finite Graphs},pdfauthor={Shengzhe Lu and Fayou Zhao}}
\begin{document}
\title[Variation of the uncentered fractional maximal operator]{Variational Estimates for the Uncentered Fractional Maximal Operator on~Finite~Graphs}
\author[S. Lu and F. Zhao]{Shengzhe Lu and Fayou Zhao$^*$}
\address[Shengzhe Lu]{Department of Mathematics, Shanghai University, Shanghai 200444, P.R. China}
\email{lushengzhe@shu.edu.cn}
\address[Fayou Zhao]{Newtouch Center for Mathematics of Shanghai University, Department of Mathematics, Shanghai University, Shanghai 200444, P.R. China}
\email{fyzhao@shu.edu.cn}
\thanks{The research was supported by National Natural Science Foundation of China (Grant No. 11971295).\\
$\ast$ Corresponding author.}
\date{}
\subjclass[2020]{42B25, 26A45, 05C12.}
\begin{abstract}
Two-sided estimates for the $(p,q)$-variation norm of the uncentered fractional maximal operator are obtained on finite connected simple graphs.
For even $n\ge4$, small fractional orders and small $q$, the minimizing graph changes from the complete graph minus a perfect matching to the complete graph at an explicit threshold in $1/p-1/q$.
For fixed $0<p<q\le\infty$, the complete graph is the unique minimizer for all sufficiently large $n$, uniformly in $0<\alpha<1$.
The optimal order of growth of the maximum is obtained for $0<p\le q\le\infty$.
Sharp constants and extremizers are given on complete graphs, complete graphs minus a perfect matching and stars of order at least four for all these exponents, and on paths in several ranges.
\end{abstract}
\keywords{uncentered fractional maximal operator, finite graph, variation, sharp constant, extremizer}
\maketitle

\section{Introduction}\label{sec 1}
Let $G=(V,E)$ be a finite connected simple undirected graph with $n\ge2$ vertices, equipped with counting measure. For $x,y\in V$, the distance $d_G(x,y)$ is the length of a shortest path joining $x$ and $y$. For each nonnegative integer $r$, let
\[
 B_G(x,r)=\{y\in V:d_G(x,y)\le r\}.
\]
Let $0<\alpha<1$. For $f:V\to\R$, the centered and uncentered fractional maximal operators are defined, respectively, by
\begin{align*}
 M_{\alpha,G}f(x)&=\max_{r\ge0}
       \frac{1}{|B_G(x,r)|^{1-\alpha}}\sum_{y\in B_G(x,r)}|f(y)|,\\
 \M f(x)&=\max_{\substack{z\in V,\,r\ge0\\x\in B_G(z,r)}}
       \frac{1}{|B_G(z,r)|^{1-\alpha}}\sum_{y\in B_G(z,r)}|f(y)|.
\end{align*}
In the second maximum, the ball need only contain $x$. Both maxima are taken over finitely many distinct balls, since every ball of radius at least the diameter of $G$ is equal to $V$.

At $\alpha=0$ these formulas give the ordinary Hardy--Littlewood maximal operators. Soria and Tradacete~\cite{ST} obtained sharp norm estimates for the centered operator on finite graphs. Xiang and Zhao~\cite{XZ} obtained sharp mixed norm estimates for its fractional analogue. For related results on directed graphs and spherical maximal operators, see Lu and Zhao~\cite{LuZD}, Zhang and Liu~\cite{ZL} and Lu, Shen and Zhao~\cite{LSZ}.

The $p$-variation of $f$ measures its change across the edges of $G$. It is given by
\begin{align*}
 \Var_p(f)&=\left(\sum_{\{u,v\}\in E}|f(u)-f(v)|^p\right)^{1/p}
 &&(0<p<\infty),\\
 \Var_\infty(f)&=\max_{\{u,v\}\in E}|f(u)-f(v)|.
\end{align*}
Each edge is counted once. For $0<p\le q\le\infty$, the problem is to find the least constant $C$ for which
\[
 \Var_q(\M f)\le C\Var_p(f)\qquad(f:V\to\R).
\]

Mixed exponents already occur in the Sobolev estimates of Kinnunen and Saksman~\cite{KS} for fractional maximal operators in Euclidean space. In dimension one, Carneiro and Madrid~\cite{CMfrac} obtained endpoint estimates on the real line and on the integers.

For $u:\mathbb Z\to\R$, let $\Delta u(j)=u(j+1)-u(j)$ and
\[
 \widetilde{\mathcal M}_\alpha u(j)
 =\sup_{I\ni j}\frac{1}{|I|^{1-\alpha}}\sum_{k\in I}|u(k)|,
\]
where $I$ ranges over all finite intervals of integers containing $j$. If $u$ has bounded variation and $\widetilde{\mathcal M}_\alpha u\not\equiv\infty$, Carneiro and Madrid~\cite[Theorem~2]{CMfrac} proved that
\[
 \|\Delta(\widetilde{\mathcal M}_\alpha u)\|_{\ell^q(\mathbb Z)}
 \le 4^{1/q}\|\Delta u\|_{\ell^1(\mathbb Z)},\qquad q=\frac{1}{1-\alpha}.
\]

On finite graphs, Liu and Xue~\cite{LX} considered variation inequalities for the centered maximal operator. Gonz\'alez-Riquelme and Madrid~\cite{GRM1,GRM2} obtained sharp estimates on complete graphs and stars. Mixed variation estimates for fractional averages also appear in~\cite{GRM1}. For the ordinary maximal operator on complete graphs, see Gonz\'alez-Riquelme, Kova\v{c} and Madrid~\cite{GKM}. Two-sided estimates on general graphs were obtained in~\cite{LuZF,LuZ} for the centered operators and in~\cite{Ord} for the ordinary uncentered operator. Wang and Zhao~\cite{WZ} investigated norm and variation inequalities for the Hardy operator on complete graphs, stars and paths.

For the uncentered fractional maximal operator, Liu, Lian and Wang~\cite[Theorems~1.5 and~1.7]{LLW} obtained sharp variation inequalities on complete graphs and stars of order $n\ge4$ at $p=1$ and $q=1/(1-\alpha)$. Here we ask how the best constant depends on the graph, the fractional order and the two variation exponents.

Even the equality problem changes with the fractional order. Adding a positive constant to a nonnegative function preserves its edge differences but increases its fractional averages by amounts depending on the ball sizes. This can change which balls attain the maximum.

Section~\ref{sec 2} gives preliminary estimates and proves attainment. In Section~\ref{sec 3} we obtain two-sided estimates for general graphs, identify minimizing graphs in several ranges and determine the order of growth of the largest constant.

Sections~\ref{sec 4} and~\ref{sec 5} concern complete graphs and complete graphs with a perfect matching deleted, respectively. Section~\ref{sec 6} determines sharp constants and extremizers on stars. Section~\ref{sec 7} treats paths for total variation, the maximum edge difference and a range of large finite exponents.

\section{Preliminaries}\label{sec 2}

Throughout, $G=(V,E)$ is a finite connected simple undirected graph on $n\ge2$ vertices.
Write $\mathscr G_n$ for the class of these graphs up to isomorphism, $x\sim y$ for adjacency and $E(H)$ for the edge set of a graph or path $H$.
Let $d_G$ denote the graph distance and write
\[
 \deg(v)=|\{w:w\sim v\}|,\quad
 \delta(G)=\min_{v\in V}\deg(v),\quad
 D=\diam(G)=\max_{x,y\in V} d_G(x,y).
\]
For $A\subseteq V$, $G[A]$ denotes the induced subgraph. We use $K_n,S_n,P_n$ for the complete graph, star and path. For even $n\ge4$, $J_n$ is obtained from $K_n$ by deleting a perfect matching.
We take $0<\alpha<1$, $\beta=1-\alpha$ and $1/\infty=0$. All logarithms are natural.

\begin{dfn}\label{dfn 2-1}
Let $\mathcal B(G)$ be the family of all distinct balls $B_G(z,r)$ with $z\in V$ and $r\in\{0,\ldots,D\}$. In this notation, for $f:V\to\R$ and $x\in V$,
\begin{equation}\label{equ 2-1}
 \M f(x)=\max_{\substack{B\in\mathcal B(G)\\x\in B}}
            \frac{1}{|B|^{1-\alpha}}\sum_{y\in B}|f(y)|.
\end{equation}
\end{dfn}

For $t\in\R$ let $t_+=\max\{t,0\}$. Write $f_v=f(v)$ and let $\mathbf 1_A$ be the indicator of $A\subseteq V$. In particular $\delta_v=\mathbf 1_{\{v\}}$.
For $f\ge0$ let
\[
 \sigma_f=\sum_{v\in V}f_v,\qquad m_f=\frac1n\sum_{v\in V}f_v,\qquad
 m_{\alpha,f}=n^{\alpha-1}\sigma_f=n^\alpha m_f .
\]
The last two quantities are the ordinary and fractional averages over $V$.

\begin{dfn}\label{dfn 2-2}
Choose an orientation of each edge of $G$. For an edge $e$ directed from $u$ to $v$, let $df(e)=f_v-f_u$. Then $\Var_p(f)=\|df\|_{\ell^p(E)}$ for $0<p\le\infty$, independently of the orientation.
For $0<p\le q\le\infty$ the sharp constant is
\begin{equation}\label{equ 2-2}
 \C_{\alpha,G;p,q}=\sup_{\Var_p(f)>0}\frac{\Var_q(\M f)}{\Var_p(f)} .
\end{equation}
\end{dfn}

An extremizer is a nonconstant function attaining~\eqref{equ 2-2}.
In the statements below we list the nonnegative extremizers. This suffices for real functions, since
\[
 \M f=\M |f|,\qquad \Var_p(|f|)\le\Var_p(f).
\]
Thus a real $f$ is extremal if and only if $|f|$ is extremal and $\Var_p(f)=\Var_p(|f|)$. For finite $p$ the latter condition is equivalent to $f_uf_v\ge0$ on each edge $\{u,v\}$.
Unless otherwise specified we take $f\ge0$.

\begin{prop}\label{prop 2-1}
For $G\in\mathscr G_n$, $0<\alpha<1$ and $0<p\le q\le\infty$, the constant \eqref{equ 2-2} is positive, finite and attained.
\end{prop}
\begin{proof}
For $\delta_v$ the maximal value at $v$ is one, and at each neighbor it is at most $2^{\alpha-1}<1$.
By homogeneity we may assume $f\ge0$ and $\sigma_f=1$. On this simplex only $f_*=(1/n,\ldots,1/n)$ has zero variation.
At $f_*$ every proper ball of size $k$ gives $k^\alpha/n<n^\alpha/n$.
As there are finitely many balls, $V$ remains optimal throughout a neighborhood of $f_*$. The quotient therefore extends continuously by zero at $f_*$ and attains a positive maximum by compactness.
\end{proof}

Positive scaling preserves the quotient. Adding $a\ge0$ to $f\ge0$ increases the average on $B$ by $|B|^\alpha a$, which depends on the ball. Any subtraction of $\min f$ will therefore be justified separately.

We next estimate the oscillation of the maximal function.
Write $\osc(f)=\max_V f-\min_V f$ and
\[
 A_\alpha(n)=\max_{1\le k<n}\{k^\alpha-kn^{\alpha-1}\}.
\]
The indices denoting lengths and cardinalities are integers.
For $1\le p\le\infty$ let $1/p+1/p'=1$, with $p'=\infty$ at $p=1$.

\begin{thm}\label{thm 2-1}
Let $G\in\mathscr G_n$, $0<\alpha<1$ and $0<p\le\infty$. Then
\[
 \osc(\M f)\le\Omega_{\alpha,p}(n)\Var_p(f),
\]
where
\[
 \Omega_{\alpha,p}(n)=
 \begin{cases}
 A_\alpha(n),&0<p\le1,\\
 \displaystyle\max_{1\le k<n}\|(\omega_{k,j})_{j=1}^{n-1}\|_{p'},&1<p\le\infty,
 \end{cases}
\]
and $\omega_{k,j}=[k^{\alpha-1}\min(k,n-j)-(n-j)n^{\alpha-1}]_+$.
This coefficient is best possible, with equality for a nonnegative monotone function on $P_n$.
\end{thm}
\begin{proof}
The centered and uncentered operators take the same global maximum, since both maximize over all balls. The uncentered minimum is at least the centered minimum. Thus
\[
 \osc(\M f)\le\osc(M_{\alpha,G} f)\le\Omega_{\alpha,p}(n)\Var_p(f)
\]
by \cite[Theorem~3.2]{LuZF}.
The same theorem gives a nonnegative nondecreasing centered extremizer on $P_n$.
At its first vertex every admissible ball is an initial interval. The fractional average on $[1,k]$ is $k^\alpha$ times the ordinary mean, and both factors are nondecreasing in $k$.
Hence both minima equal $m_{\alpha,f}$, proving sharpness.
\end{proof}

We will also use
\begin{equation}\label{eq osc}
 \osc(\M f)\le A_\alpha(n)\osc(f),\qquad
 \osc(f)\le D^{(1-1/p)_+}\Var_p(f)\qquad(f\ge0).
\end{equation}
For the first inequality subtract the whole-graph average from the average on a maximizing ball $B$. If $|B|=k<n$, the difference is at most
$(k^{\alpha-1}-n^{\alpha-1})\sum_{B}(f_v-\min f)$, since $k^\alpha\le n^\alpha$.
For the second, sum along a shortest path between a minimum and a maximum, using H\"older for $p>1$ and subadditivity of $x^p$ for $p\le1$.

For disjoint $X,Y\subseteq V$ let $E(X,Y)$ consist of the edges joining them. With $\partial_E A=E(A,V\setminus A)$ let
\[
 \lambda(G)=\min_{\varnothing\ne A\subsetneq V}|\partial_E A|,\qquad
 \kappa(G)=\max_{A\subseteq V}|\partial_E A|.
\]
\begin{lem}\label{lem:cuts}
For $h:V\to\R$, $0<p\le1$ and $p\le r\le\infty$,
\begin{equation}\label{eq:minimum-cut}
 \osc(h)\le\lambda(G)^{-1/p}\Var_p(h),\qquad
 \Var_r(h)\le\lambda(G)^{1/r-1/p}\Var_p(h).
\end{equation}
For $1\le r\le\infty$ one also has $\Var_r(h)\le\kappa(G)^{1/r}\Var_\infty(h)$.
\end{lem}
\begin{proof}
Each edge contributes for a set of levels of length $|dh(e)|$, so the discrete coarea formula~\cite{Tillich} gives
\[
 \Var_1(h)=\int_{\min h}^{\max h}|\partial_E\{h>t\}|\,dt\ge\lambda(G)\osc(h).
\]
For $R=\osc(h)>0$, use
$\Var_p(h)^p\ge R^{p-1}\Var_1(h)$ and, for finite $r\ge p$,
$\Var_r(h)^r\le R^{r-p}\Var_p(h)^p$.
At infinity use $\Var_\infty(h)\le R$.

For $b=\Var_\infty(h)>0$, the cut estimate~\cite[Lemma~2.3]{Ord} on the whole edge set gives $\Var_1(h)\le b\kappa(G)$. Hence
$\Var_r(h)^r\le b^{r-1}\Var_1(h)\le b^r\kappa(G)$ for $1\le r<\infty$.
The endpoint $r=\infty$ and constant functions are immediate.
\end{proof}

\Needspace{7\baselineskip}
On $K_n$ a ball containing a given vertex is either its singleton or $V$. Thus the centered and uncentered fractional maximal operators coincide. By~\cite[Theorem~4.3]{LuZF},
\begin{equation}\label{eq:complete-known}
 \C_{\alpha,K_n;p,q}=(1-n^{\alpha-1})(n-1)^{1/q-1/p},
 \qquad n\ge2,\quad 0<p\le q\le\infty .
\end{equation}
For the ordinary diagonal case, see~\cite[Theorem~1]{GKM} and~\cite[Theorem~4.1]{Ord}.

\section{Variational estimates for general graphs}\label{sec 3}

In this section, for $0<p\le q\le\infty$ write
\[
 s=\frac1p-\frac1q,\qquad
 F(x)=\frac{1-(1+x)^{\alpha-1}}{x^s}\quad(x\ge1).
\]
Let $\ell_G(v,x)$ be the smallest cardinality of a ball containing both $v$ and $x$.
A point mass satisfies
\begin{equation}\label{eq mass}
 \M\delta_v(x)=\ell_G(v,x)^{\alpha-1},\qquad
 \Var_p(\delta_v)=\deg(v)^{1/p}.
\end{equation}
Indeed a ball containing $v$ contributes $|B|^{\alpha-1}$ and the others contribute zero.

\begin{thm}\label{thm 3-1}
Let $G\in\mathscr G_n$, $n\ge2$, $0<\alpha<1$ and $0<p\le q\le\infty$. Then
\begin{equation}\label{eq geometry}
 F(\delta(G))\le\C_{\alpha,G;p,q}\le
 |E|^{1/q} A_\alpha(n) D^{(1-1/p)_+}.
\end{equation}
The lower bound is sharp at prescribed minimum degree when the order may vary.
\end{thm}
\begin{proof}
At a minimum-degree vertex $v$, the ball $B_G(v,1)$ is a smallest nonsingleton ball. Thus for $g=\M\delta_v$,
\[
 g_v=1,\qquad g_w=(1+\delta(G))^{\alpha-1}\quad(w\sim v).
\]
Keeping just the incident edges in~\eqref{eq mass} gives
\[
 \frac{\Var_q(g)}{\Var_p(\delta_v)}
 \ge\frac{\delta(G)^{1/q}}{\delta(G)^{1/p}}
       \big[1-(1+\delta(G))^{\alpha-1}\big]=F(\delta(G)).
\]
The complete graph on $\delta(G)+1$ vertices attains this bound by~\eqref{eq:complete-known}.

For the upper bound, let $f\ge0$ and $g=\M f$. Each edge difference of $g$ is at most $\osc(g)$. Hence~\eqref{eq osc} gives
\[
 \Var_q(g)\le |E|^{1/q}\osc(g)
 \le |E|^{1/q}A_\alpha(n)D^{(1-1/p)_+}\Var_p(f).
\]
Taking the supremum over nonconstant $f$ proves~\eqref{eq geometry}.
\end{proof}

One can retain every edge in the lower test when the balls of $G$ are known. In fact \eqref{eq mass} gives
\[
 \C_{\alpha,G;p,q}\ge
 \max_{v\in V}
 \frac{\|(\ell_G(v,x)^{\alpha-1}-\ell_G(v,y)^{\alpha-1})_{\{x,y\}\in E}\|_q}
      {\deg(v)^{1/p}} .
\]

We next give estimates that depend only on the order of the graph and the parameters $\alpha,p,q$. For $0<q<1$, let
\[
 h_q=\frac{\Gamma((1+q)/2)\Gamma(1-q/2)}{2^{1+q}\sqrt{\pi}}.
\]
Recall that $\Omega_{\alpha,p}(n)$ is the oscillation constant in Theorem~\ref{thm 2-1}.

\Needspace{10\baselineskip}
\begin{thm}\label{thm:fixed-order}
Let $G\in\mathscr G_n$, $n\ge3$, $0<\alpha<1$ and $0<p\le q\le\infty$. Then
\begin{equation}\label{eq order}
 \min\left\{1-2^{\alpha-1},
     \frac{1-n^{\alpha-1}}{(n-1)^{1/p-1/q}}\right\}
 \le\C_{\alpha,G;p,q}\le U_{\alpha,n;p,q}.
\end{equation}
For $0<q<1$, the upper bound is
\[
 U_{\alpha,n;p,q}=\big[1+h_q(n-1)^2\big]^{1/q}A_\alpha(n).
\]
For $1\le q\le\infty$, it is
\[
 U_{\alpha,n;p,q}=\left\lfloor\frac{n^2}{4}\right\rfloor^{1/q}\Omega_{\alpha,p}(n).
\]
\end{thm}
\begin{proof}
For the lower bound, Theorem~\ref{thm 3-1} reduces the problem to comparing $F$ at different degrees. Recall that $\beta=1-\alpha$ and $s=1/p-1/q$. Logarithmic differentiation gives
\[
 \frac{xF'(x)}{F(x)}
 =\frac{\beta x}{(1+x)((1+x)^\beta-1)}-s.
\]
The derivative of the fraction has the sign of $(1+x)^\beta(1-\beta x)-1$, which is negative since $(1+x)^{-\beta}>1-\beta x$ for $x>0$. Thus $\log F$ is strictly concave as a function of $\log x$~\cite{LuZF}. For $1\le a<x<b$ it follows that
\[
 F(x)>\min\{F(a),F(b)\}.
\]
Since $1\le\delta(G)\le n-1$, the lower bound follows by comparing $F(1)$ and $F(n-1)$.

Let $f\ge0$ and $g=\M f$. Every cut has at most $\lfloor n^2/4\rfloor$ edges. For $1\le q\le\infty$, Lemma~\ref{lem:cuts} and Theorem~\ref{thm 2-1} give
\begin{align*}
 \Var_q(g)
 &\le\kappa(G)^{1/q}\Var_\infty(g)
 \le\left\lfloor\frac{n^2}{4}\right\rfloor^{1/q}\osc(g)\\
 &\le\left\lfloor\frac{n^2}{4}\right\rfloor^{1/q}
        \Omega_{\alpha,p}(n)\Var_p(f).
\end{align*}

Suppose $0<p\le q<1$. For a set $U\subseteq V$ of size $k\ge2$, we have
\begin{equation}\label{eq subset}
 \sum_{\{i,j\}\in E(G[U])}|g_i-g_j|^q
 \le h_q k^2\osc(g)^q.
\end{equation}
Indeed, if $g$ is nonconstant, let $\mu$ assign mass $1/k$ to $(g_i-\min g)/\osc(g)$ for each $i\in U$. The interval energy inequality~\cite{Bjorck,CL}, in the normalization of~\cite[Eq.~(3.2)]{Ord}, gives
\[
 \frac{1}{2k^2}\sum_{i,j\in U}
 \frac{|g_i-g_j|^q}{\osc(g)^q}
 =\frac12\iint_{[0,1]^2}|x-y|^q\,d\mu(x)\,d\mu(y)\le h_q.
\]
Each edge occurs twice in the sum. For constant $g$, \eqref{eq subset} is immediate.

If $\lambda(G)=1$, delete a bridge. The sum of the squares of the component orders, omitting singletons, is at most $(n-1)^2$. Indeed, when both components have at least two vertices, this sum is at most $4+(n-2)^2\le(n-1)^2$. Apply~\eqref{eq subset} to the components and bound the difference across the bridge by $\osc(g)$. Since $p\le1$, Theorem~\ref{thm 2-1} gives
\[
 \Var_q(g)^q\le[1+h_q(n-1)^2]\osc(g)^q
 \le[1+h_q(n-1)^2]A_\alpha(n)^q\Var_p(f)^q.
\]
If $\lambda(G)\ge2$, apply~\eqref{eq subset} to $V$ and use~\eqref{eq osc} and~\eqref{eq:minimum-cut} to get
\[
 \Var_q(g)^q\le h_q n^2 A_\alpha(n)^q\lambda(G)^{-q/p}\Var_p(f)^q.
\]
For $n\ge4$, we have $n^2\lambda(G)^{-q/p}\le n^2/2\le(n-1)^2$. For $n=3$ the only graph without a bridge is $K_3$, and~\eqref{eq:complete-known} gives $\C_{\alpha,K_3;p,q}\le A_\alpha(3)$.
\end{proof}

We next give sufficient conditions for the complete graph to be the unique minimizer.

\Needspace{12\baselineskip}
\begin{thm}\label{thm:complete-minimum}
Let $n\ge3$, $0<\alpha<1$ and $0<p\le q\le\infty$.
If $F(n-1)<F(1)$, or if $F(n-1)=F(1)$ and $q<\infty$, then
\[
 \min_{G\in\mathscr G_n}\C_{\alpha,G;p,q}
 =\frac{1-n^{\alpha-1}}{(n-1)^{1/p-1/q}},
\]
and $K_n$ is the unique minimizer. A sufficient condition is
\begin{equation}\label{eq sufficient}
 (n-1)^{1/p-1/q}\ge\frac{\log n}{\log 2}.
\end{equation}
The same conclusion holds if $0<p\le1$ and $F(n-1)<F(2)$. In particular, it holds for $n\ge9$, $0<p\le1$ and $2\le q\le\infty$.
\end{thm}
\begin{proof}
By~\eqref{eq:complete-known}, $K_n$ gives $F(n-1)$. If $F(n-1)<F(1)$, every smaller degree gives a strictly larger value of $F$ by the proof of Theorem~\ref{thm:fixed-order}. Theorem~\ref{thm 3-1} then excludes every noncomplete graph.

If $F(n-1)=F(1)$, only graphs with a leaf remain to be considered. Let $v$ be a leaf, $x$ its neighbor and $y$ a neighbor of $x$ distinct from $v$. For $g=\M\delta_v$, we have
\[
 g_v=1,\qquad g_x=2^{\alpha-1},\qquad g_y\le3^{\alpha-1}.
\]
Indeed, every ball containing $v,y$ has at least three vertices. The first drop is $F(1)$ and the second is positive. For finite $q$, this gives $\C_{\alpha,G;p,q}\ge\Var_q(g)>F(1)$ since $\Var_p(\delta_v)=1$.

For $1<k<n$, the strict decrease of $(1-e^{-t})/t$ on $(0,\infty)$ gives
\begin{equation}\label{eq log-ratio}
 \frac{1-n^{\alpha-1}}{1-k^{\alpha-1}}<\frac{\log n}{\log k}.
\end{equation}
Taking $k=2$ shows that~\eqref{eq sufficient} implies $F(n-1)<F(1)$.

Now suppose $p\le1$ and $F(n-1)<F(2)$. For $2\le\delta(G)<n-1$ use the same comparison on $[2,n-1]$. For a graph with a leaf, use the same $v,x,y$ and $g$ as above. The two drops give
\[
 \Var_q(g)\ge\min\{1,2^{1/q-1}\}(1-3^{\alpha-1})
 \ge 2^{-s}(1-3^{\alpha-1})=F(2).
\]
Here we used subadditivity for $q\le1$ and the power mean inequality for $q>1$, with the maximum at $q=\infty$.

Finally, for $n\ge9$, $p\le1$ and $q\ge2$, we have $s\ge1/2$. Since $\log x/\sqrt{x-1}$ decreases for $x\ge9$,
\[
 \frac{\log n}{\log3}\le\sqrt{\frac{n-1}{2}}
 \le\left(\frac{n-1}{2}\right)^s.
\]
Taking $k=3$ in~\eqref{eq log-ratio} yields $F(n-1)<F(2)$.
\end{proof}
For $0<p\le1$ and $q=\infty$ the complete graph is the unique minimizer at every order. Indeed $s\ge1$ and $x\mapsto 1-(1+x)^{\alpha-1}$ is strictly concave and vanishes at zero, so $F(n-1)<F(1)$ for $n>2$.

For $n=3$ and $0<p\le1$, the two positive drops in the leaf test are unequal by strict convexity of $x^{\alpha-1}$. Hence their $q$-norm exceeds $F(2)$ unless $p=q=1$. At this pair $K_3$ and $P_3$ tie. Indeed, strict convexity of $x^{\alpha-1}$ gives
\[
 1+3^{\alpha-1}>2^\alpha,\qquad A_\alpha(3)=1-3^{\alpha-1}.
\]
If $g=\widetilde M_{\alpha,P_3}f$ is monotone along the path, use $\Var_1(g)=\osc(g)$ and~\eqref{eq osc}.

Otherwise the center is a strict peak or both endpoints are strict peaks. A strict peak uses its singleton, since every larger ball containing it also contains a neighbor. Thus on either descending edge
\[
 g_i-g_j\le f_i-2^{\alpha-1}(f_i+f_j)
 \le(1-2^{\alpha-1})(f_i-f_j).
\]
Adding the two inequalities gives the required upper estimate.

\Needspace{9\baselineskip}
For smaller $q$ both the degree and the number of edges carrying a nonzero difference matter.
We first record the counting estimate needed for an indicator test.

\begin{lem}\label{lem cost}
Suppose $n\ge4$ and $G\in\mathscr G_n$ is neither $K_n$ nor, when $n$ is even, $J_n$.
Write $m=\delta(G)+1$.
There is a set $A$ of size $1\le t<m$ such that, for
\[
 X=\bigcup_{\substack{B\in\mathcal B(G),\ |B|=m\\ A\subset B}}(B\setminus A),\qquad
 Y=V\setminus(A\cup X),
\]
the numbers $a=|\partial_E A|$ and $b=|E(X,Y)|$ of cut edges and edges between $X,Y$~satisfy
\begin{equation}\label{eq cost}
 b\ge1,\qquad \frac ab\log\frac{m}{m-t}\le 2(n-1)\log n .
\end{equation}
\end{lem}
\begin{proof}
Take $A,X,Y$ as in~\cite[Lemma~2.2]{Ord}. If $t=1$, use $a\le n-1$.
If $t\ge2$ and $m\le n-2$, then $n\ge5$ and the counting estimate of~\cite[Lemma~3.3]{Ord} gives
\[
 \frac ab\log\frac m{m-t}\le\frac{5n}2<2(n-1)\log n .
\]
The counting estimate depends only on the balls of size $m$ and the edges joining the three sets.

If $m=n-1$, the missing edges form a nonempty matching with $h\ge1$ unmatched vertices.
Every ball of size $m$ omits one matched vertex, and each such omission is possible.
Let $A$ consist of all matched vertices except one. Then $X$ consists of the $h$ unmatched vertices and $Y$ consists of the omitted vertex. Thus
\[
 b=h,\qquad a\le(n-h-1)(h+1),\qquad a/b\le2(n-1),
\]
which proves~\eqref{eq cost}.
\end{proof}

\Needspace{9\baselineskip}
\begin{thm}\label{thm:switch}
Let $n\ge4$, $0<\alpha<1$ and $0<p\le q<\infty$ satisfy
\begin{equation}\label{eq smallrange}
 n^{1-\alpha}\ge n-1,\qquad 5qn\log n\le1 .
\end{equation}
For odd $n$, only $K_n$ minimizes $\C_{\alpha,G;p,q}$ over $\mathscr G_n$, and the minimum is $F(n-1)$.
For even $n$ the minimum is $\min\{F(n-2),F(n-1)\}$.
The minimizing graph is $J_n$ or $K_n$ according as $s=1/p-1/q$ is below or above
\begin{equation}\label{eq switch}
 s_*=\frac{\log\big[(1-n^{\alpha-1})/(1-(n-1)^{\alpha-1})\big]}
              {\log\big[(n-1)/(n-2)\big]} .
\end{equation}
At $s=s_*$ exactly these two graphs minimize.
\end{thm}
\begin{proof}
Fix a graph outside these families and use Lemma~\ref{lem cost}.
If $F(m-1)>F(n-1)$, Theorem~\ref{thm 3-1} settles the comparison.
Otherwise strict concavity in $\log x$~gives
\begin{equation}\label{eq small slope}
 s\le\frac{\beta(m-1)}{m(m^\beta-1)} .
\end{equation}
Indeed the derivative of $\log F$ with respect to $\log x$ at $m-1$ is at least the nonnegative secant slope to $n-1$.

For $g=\M\mathbf 1_A$, the sets in Lemma~\ref{lem cost} give
\[
 g_x\ge1\quad(x\in A),\qquad g_x=tm^{-\beta}\quad(x\in X),\qquad
 g_y\le t(m+1)^{-\beta}\quad(y\in Y).
\]
Indeed, at $y\in Y$ a ball of size $m$ contains at most $t-1$ points of $A$, and $(t-1)m^{-\beta}<t(m+1)^{-\beta}$ since $t<m$.

We estimate the drops across the two sets of edges separately. Since $m^\alpha\le n/(n-1)\le1+1/m$ and $t\le m-1$, the drop across $\partial_E A$ is at least
\[
 1-tm^{-\beta}\ge1-\frac tm\left(2-\frac tm\right)
 =\left(1-\frac tm\right)^2 .
\]
On $E(X,Y)$ we use $\beta\ge\log(n-1)/\log n\ge1/2$ to obtain
\[
 t[m^{-\beta}-(m+1)^{-\beta}]
 =t\int_m^{m+1}\beta x^{-1-\beta}\,dx
 \ge\frac{\beta}{n^{1+\beta}}\ge n^{-3}.
\]
Let $r=1-t/m$ and $u=\max\{1,(a/(n-1))^s\}$. Counting the $a$ edges of the first type and the $b$ edges of the second gives
\[
 \Var_q(g)^q\ge ar^{2q}+bn^{-3q},\qquad
 \Var_p(\mathbf 1_A)^q=a^{q/p}=a^{1+sq}.
\]
Dividing and using $(a/(n-1))^s\le u$ yields
\begin{equation}\label{eq gain}
 (n-1)^{sq}\C_{\alpha,G;p,q}^q
 \ge (r^2/u)^q+\frac ba (n^{-3}/u)^q .
\end{equation}

We claim $\log u\le\tfrac12\log(1/r)$.
For $t=1$ this follows from $a\le n-1$.
For $t\ge2$ we have $m\ge3$, $m^\beta>m-1$ and $a\le t(n-1)$. Indeed $m^\alpha\le n/(n-1)<m/(m-1)$.
By \eqref{eq small slope},
\[
 \log u\le\frac{m-1}{m(m-2)}\log t
 \le\frac{4\log t}{3(m-1)}
 \le\frac{t}{2(m-1)}
 \le\frac12\log\frac{m}{m-t}.
\]
Here $(m-1)^2/[m(m-2)]\le4/3$, $\log t/t\le1/e<3/8$ and
$-\log(1-t/m)\ge t/(m-t/2)$ by integration.

It follows from \eqref{eq cost} and \eqref{eq smallrange} that
\[
 \frac ab[1-(r^2/u)^q]
 \le\frac{5qa}{2b}\log(1/r)
 \le1-\frac1n
 <n^{-4q}\le(n^{-3}/u)^q .
\]
Indeed $u\le r^{-1/2}\le n$ and $4q\log n<1/n$.
Thus \eqref{eq gain} gives $\C_{\alpha,G;p,q}>(n-1)^{-s}>F(n-1)$.

It remains to compare the two candidates.
The complete graph has value $F(n-1)$ by \eqref{eq:complete-known}.
For even $n$, $(n-1)^{\alpha-1}\le n/(n-1)^2<1/2$.
Theorem~\ref{thm 5-2}\textup{(i)}, proved independently in Section~\ref{sec 5}, gives $F(n-2)$ on $J_n$.
Their ratio
\[
 \frac{F(n-2)}{F(n-1)}=
 \frac{1-(n-1)^{\alpha-1}}{1-n^{\alpha-1}}
 \left(\frac{n-1}{n-2}\right)^s
\]
is strictly increasing in $s$ and equals one exactly at \eqref{eq switch}.
\end{proof}

For fixed $n\ge4$ with $n^{1-\alpha}\ge n-1$, consider the diagonal $p=q$ as $p\downarrow0$. On every graph other than $K_n$ and $J_n$, the indicator above has $a$ nonzero differences and its maximal function has at least $a+b$. Thus
\[
 \liminf_{p\downarrow0}\C_{\alpha,G;p,p}^{\,p}\ge\frac{a+b}a>1,
 \qquad \lim_{p\downarrow0}\C_{\alpha,G;p,p}=\infty .
\]

\Needspace{10\baselineskip}
We conclude the estimates for general graphs by determining the order of growth of the maximum.

\begin{thm}\label{thm growth}
For $0<\alpha<1$ and $0<p\le q\le\infty$, as $n\to\infty$,
\begin{equation}\label{eq growth}
 \max_{G\in\mathscr G_n}\C_{\alpha,G;p,q}
 \asymp_q (1-\alpha)n^{\alpha+(1-1/p)_++2/q}.
\end{equation}
The comparison constants are absolute for $q\ge1$, and for $q<1$ they are absolute after both sides are raised to the power $q$.

For fixed $p<q$ the unique minimizer is $K_n$ for all sufficiently large $n$, uniformly in $\alpha$.
For fixed $0<\alpha<1$, uniformly for $0<p\le1$,
\[
 \lim_{n\to\infty}\min_{G\in\mathscr G_n}\C_{\alpha,G;p,p}=1 .
\]
\end{thm}

\begin{proof}
Since $x^\alpha\le1+\alpha(x-1)$ on $[0,1]$,
\[
 A_\alpha(n)=n^\alpha\max_{1\le k<n}[(k/n)^\alpha-k/n]\le\beta n^\alpha .
\]
The upper bound follows from~\eqref{eq geometry}, $D<n$ and $|E|\le n^2/2$.

For the lower bound use the construction in~\cite[proof of Theorem~3.5]{Ord}. Let $k=\lfloor(n-1)/3\rfloor$. To a path $u,x_1,\ldots,x_k$ add disjoint sets $X,Y$ of sizes $k$ and $b=n-2k-1$. Join $u$ to all of $X$ and each vertex of $X$ to all of $Y$, with no other edges.

Let $f$ vanish on $X\cup Y\cup\{u\}$ and set
\[
 f(x_i)=
 \begin{cases}
 1,&0<p\le1,\\
 i,&1<p\le\infty .
 \end{cases}
\]
For $x\in X$ use the ball $B_G(x_k,k+1)$. Every ball meeting $Y$ and some $x_i$ contains $X\cup Y\cup\{u\}$ and an initial segment of the path, by the same distance calculation as in~\cite{Ord}. Extending the segment increases the fractional average. Thus $g=\M f$ satisfies
\[
 g_x\ge(n-b)^{-\beta}\sigma_f\quad(x\in X),\qquad
 g_y=n^{-\beta}\sigma_f\quad(y\in Y).
\]
The $kb$ edges joining $X$ to $Y$ give
\[
 \C_{\alpha,G;p,q}\ge(kb)^{1/q}
 [(n-b)^{-\beta}-n^{-\beta}]\frac{\sigma_f}{\Var_p(f)} .
\]
By integration the bracket is at least $\beta b n^{-1-\beta}$. Also
\[
 \frac{\sigma_f}{\Var_p(f)}=
 \begin{cases}
 k,&0<p\le1,\\[2pt]
 k(k+1)/(2k^{1/p}),&1<p\le\infty .
 \end{cases}
\]
Since $k,b$ are comparable to $n$, this proves~\eqref{eq growth}.

\smallskip
We turn to the minimum. For fixed $p<q$, condition~\eqref{eq sufficient} holds for all large $n$, independently of $\alpha$, since $(n-1)^{1/p-1/q}/\log n\to\infty$.

For $p=q\le1$ the complete graph gives the upper bound $1-n^{\alpha-1}$. Suppose that along a sequence with $n\to\infty$ we have $\C_{\alpha,G;p,p}\le1-\varepsilon$ for some fixed $0<\varepsilon<1$, allowing $p$ to vary in $(0,1]$. By~\eqref{eq geometry},
\[
 1-(1+\delta(G))^{\alpha-1}\le1-\varepsilon,
 \qquad 1+\delta(G)\le\varepsilon^{-1/(1-\alpha)} .
\]
A minimum-degree singleton therefore has bounded cut size. Following~\cite[proof of Theorem~3.4]{Ord}, choose the smallest fixed cut size $a$ attained along a subsequence by nonempty sets $A$ of bounded size.

Let $g=\M\mathbf 1_A$ and fix $0<t<\varepsilon$. Each vertex of $\{g>t\}$ lies in a ball $B$ meeting $A$ with
\[
 t<|B|^{\alpha-1}|A\cap B|\le |B|^{\alpha-1}|A|,
 \qquad |B|<(|A|/t)^{1/(1-\alpha)} .
\]
There are boundedly many such balls. On a shortest path from $A\cap B$ to the center, the first step has at most $a+|A|-1$ choices. Every subsequent step starts strictly inside $B$ and has at most $|B|$ choices. The radius can also be taken smaller than $|B|$. Hence $\{g>t\}$ has bounded size.

Consequently, for large $n$ every level set $\{g>v\}$, $t\le v<1$, has cut size at least $a$. All these sets contain $A$, so a subsequence with a fixed smaller cut would contradict the choice of $a$.
Let $h=(\min\{g,1\}-t)_+/(1-t)$. For $0\le u<1$,
\[
 \{h>u\}=\{g>t+(1-t)u\},
 \qquad \Var_1(h)=\int_0^1|\partial_E\{h>u\}|\,du\ge a .
\]
Since $0\le h\le1$ and $p\le1$, truncation gives
\begin{align*}
 \Var_p(g)^p&\ge(1-t)^p\Var_p(h)^p
 \ge(1-t)^p\Var_1(h)\\
 &\ge(1-t)^p a>(1-\varepsilon)^p\Var_p(\mathbf 1_A)^p .
\end{align*}
This contradiction proves the uniform limit.
\end{proof}

\section{Extremizers on complete graphs}\label{sec 4}

\begin{thm}\label{thm 4-1}
For $n\ge2$, $0<\alpha<1$ and $0<p\le q\le\infty$,
\[
 \C_{\alpha,K_n;p,q}=(1-n^{\alpha-1})(n-1)^{1/q-1/p}.
\]
The extremizers are precisely $b\delta_v$ with $v\in V$ and $b>0$.
\end{thm}

\begin{proof}
By~\eqref{eq:complete-known} it suffices to characterize equality. Each $\delta_v$ attains the bound, since the $n-1$ nonzero edge differences decrease from one to $1-n^{\alpha-1}$.
Conversely, suppose $f\ge0$ is nonconstant and positive at two or more vertices. We may assume $g=\widetilde M_{\alpha,K_n}f$ is nonconstant, since otherwise the quotient vanishes.

For $0<p=q<\infty$ let $x_i=f_i/\sigma_f$ and
\[
 \mathcal F_p(t)=\frac{\sum_{i<j}|(x_i-t)_+-(x_j-t)_+|^p}{(1-t)^p}
 \qquad(1/n\le t<1).
\]
Since $g_i/\sigma_f=n^{\alpha-1}+(x_i-n^{\alpha-1})_+$, the common term cancels on each edge.
By monotonicity in the truncation level~\cite[Lemma~4.2]{LuZF},
\[
 \frac{\Var_p(g)^p}{(1-n^{\alpha-1})^p\sigma_f^p}
 =\mathcal F_p(n^{\alpha-1})\le \mathcal F_p(1/n)\le\Var_p(x)^p .
\]
The last estimate is the ordinary complete-graph inequality, since the ordinary maximal function of $x$ is $\max\{x_i,1/n\}$.
Thus equality would force $f$ to be an ordinary extremizer. By~\cite[Theorem~4.1]{Ord} it takes a value $b$ at one vertex and a common value $a<b$ elsewhere.
Our support assumption gives $a>0$. But then
\[
 (b-m_{\alpha,f})_+
 =[(1-n^{\alpha-1})(b-a)-(n^\alpha-1)a]_+
 <(1-n^{\alpha-1})(b-a).
\]
This is strict on all $n-1$ nonconstant edges, a contradiction.

For $q=\infty$, choose $i$ with $f_i=b=\max f$. Since $\min f\le m_{\alpha,f}$, we have
$\Var_\infty(g)=b-m_{\alpha,f}>0$.
In fact
\[
 \frac{1-n^{\alpha-1}}{n-1}\sum_{j\ne i}(b-f_j)-(b-m_{\alpha,f})
 =\frac{n^\alpha-1}{n-1}(\sigma_f-b)>0 .
\]
The sum is at most $(n-1)^{1-1/p}\Var_p(f)$ by H\"older for $p\ge1$.
For $p<1$ bound it by $\Var_1(f)$ and apply \eqref{eq:minimum-cut} with
$\lambda(K_n)=\min_{1\le k<n}k(n-k)=n-1$.
This proves the strict inequality for $q=\infty$.

Finally, if $p<q<\infty$, then $|dg(e)|^q\le\Var_\infty(g)^{q-p}|dg(e)|^p$ on each edge. Hence
\begin{align*}
 \Var_q(g)&\le\Var_\infty(g)^{1-p/q}\Var_p(g)^{p/q}\\
 &<(1-n^{\alpha-1})(n-1)^{-(1-p/q)/p}\Var_p(f)\\
 &=(1-n^{\alpha-1})(n-1)^{1/q-1/p}\Var_p(f).
\end{align*}
Both powers in the first line are positive, so the strict endpoint bounds apply.
\end{proof}

\section{Complete graphs minus a perfect matching}\label{sec 5}

Let $n\ge4$ be even and $G=J_n$. Write $i^*$ for the partner of $i$ in the deleted matching. Besides singletons and $V$, the balls are exactly
\[
 B_G(i^*,1)=V\setminus\{i\},\qquad i\in V.
\]
Any two vertices lie in such a ball. Thus $\M\delta_v$ is one at $v$ and $(n-1)^{\alpha-1}$ elsewhere. Since $v$ has $n-2$ neighbors, the point mass gives the quotient
\begin{equation}\label{equ 5-1}
 [1-(n-1)^{\alpha-1}](n-2)^{1/q-1/p}.
\end{equation}

First let $f_1=\min f=0$, $f_2=\min_{j\ne1}f_j$ and $g=\M f$. As in the ordinary case~\cite{Ord}, at each vertex other than $1$ the best ball of size $n-1$ omits $1$. At $1$ it omits $2$, whether or not $1,2$ are partners. Writing $m_*=(n-1)^{\alpha-1}\sigma_f$ and comparing with the whole graph gives
\begin{equation}\label{eq Jball}
 \begin{gathered}
 g_i=\max\{f_i,m_*\}\quad(i\ne1),\qquad g_1=m_*-\gamma,\\
 \gamma=\min\{(n-1)^{\alpha-1}f_2,\,m_*-m_{\alpha,f}\}.
 \end{gathered}
\end{equation}
Call $i$ high if $f_i>m_*$ and low otherwise. Both $1$ and $2$ are low since $m_*\ge(n-1)^\alpha f_2$.

To justify this normalization, add $a\ge0$ to $f$. For $\M(f+a)-a$, formula \eqref{eq Jball} holds with $m_*$ and $\gamma$ replaced by
\begin{align*}
 m_*(a)&=\max\{m_*+[(n-1)^\alpha-1]a,\,m_{\alpha,f}+(n^\alpha-1)a\},\\
 \gamma(a)&=\min\{(n-1)^{\alpha-1}f_2,\,m_*(a)-m_{\alpha,f}-(n^\alpha-1)a\}.
\end{align*}
Indeed the two nonsingleton averages increase at rates $(n-1)^\alpha$ and $n^\alpha$ before subtracting $a$. Thus $m_*(a)$ increases strictly and $\gamma(a)$ is nonincreasing. Raising the common threshold can only decrease or preserve differences off $1$. At $1$ the difference to a neighbor $i$ is $(f_i-m_*(a))_++\gamma(a)$, also nonincreasing. It suffices to prove the bounds for $f_1=0$ and then check equality under positive shifts.

For $0<p\le r\le1$, Lemma~\ref{lem:cuts} gives
\begin{equation}\label{eq Jcut}
 \Var_r(f)\le(n-2)^{1/r-1/p}\Var_p(f).
\end{equation}
Indeed a cut whose smaller side has $k$ vertices has at least $k(n-k-1)\ge n-2$ edges, with equality for a singleton.

We first consider $1\le q\le\infty$.
\begin{thm}\label{thm 5-1}
Let $n\ge4$ be even, $0<\alpha<1$, $0<p\le q\le\infty$ and $q\ge1$.
If $n\ge6$ or $p\le1$, then
\[
 \C_{\alpha,J_n;p,q}=[1-(n-1)^{\alpha-1}](n-2)^{1/q-1/p},
\]
and the extremizers are exactly the positive multiples of point masses.

\Needspace{9\baselineskip}
If $n=4$ and $1<p\le q\le\infty$, let $1/p+1/p'=1$. Then
\[
 \C_{\alpha,J_4;p,q}=2^{1/q-1/p}
 \max\left\{1-3^{\alpha-1},\ (3^{\alpha-1}-4^{\alpha-1})\|(3,1)\|_{p'}\right\}.
\]
The first entry corresponds to point masses. The second corresponds, up to positive multiples and symmetries, to
\[
 f_1=0,\quad f_j=1\ (j\sim1),\quad f_{1^*}=1+3^{1-p'} .
\]
Take the family for the larger entry, or both families in case of equality.
\end{thm}

\begin{proof}
By \eqref{eq Jcut} with $r=1$, the bound for $(1,q)$ implies that for $(p,q)$ when $p<1$. Equality then requires equality at $(1,q)$, and point masses attain both. We therefore assume $1\le p\le q\le\infty$.

We first estimate the difference $\gamma$ at the minimum. Let $x$ be the mean of $f$ over the neighbors of $1$ and $y=f_{1^*}-x$. On the two disjoint sets of edges from these neighbors to $1$ and $1^*$, the signed differences $f_j-f_1$ and $f_{1^*}-f_j$ have means $x$ and $y$. Thus
\[
 (n-2)^{1/p}\|(x,y)\|_p\le\Var_p(f),\qquad
 \sigma_f=(n-1)x+y\le\|(n-1,1)\|_{p'}\|(x,y)\|_p .
\]
Here $1/p+1/p'=1$, with the usual maximum at infinity. By \eqref{eq Jball},
\begin{equation}\label{eq Jflat}
 \frac{(n-2)^{1/p}\gamma}{\Var_p(f)}
 \le [(n-1)^{\alpha-1}-n^{\alpha-1}]\|(n-1,1)\|_{p'} .
\end{equation}
In the absence of high vertices this controls the whole quotient, since $\Var_q(g)=(n-2)^{1/q}\gamma$.

Recall that $\beta=1-\alpha$. The mean value theorem and $e^t>1+t$ for $t>0$ give
\[
 1-(1-1/n)^\beta<\frac{\beta}{n-1},\qquad
 (n-1)^\beta-1>\beta\log(n-1).
\]
For $n\ge6$, $\|(n-1,1)\|_{p'}/(n-1)\le n/(n-1)<\log(n-1)$. For $n=4$, $p=1$, this ratio is $1<\log3$. In both cases the right side of \eqref{eq Jflat} is strictly below $1-(n-1)^{\alpha-1}$. Moreover, for every $n$ it is below $(n-1)^{\alpha-1}$, since $\|(n-1,1)\|_{p'}\le n$ and $(1-1/n)^\beta>1-1/n$.

Thus the right side of \eqref{eq Jflat} can reach or exceed $1-(n-1)^{\alpha-1}$ only for $n=4$, $p>1$ and $3^{\alpha-1}>1/2$. Equality in the mean and H\"older inequalities requires equal values on the two neighbors of $1$ and $y=3^{1-p'}x$. For $p=\infty$ both means must equal the maximum edge difference. Conversely, with $x=1$ and $y=3^{1-p'}\in(0,1]$,
\[
 3^{\alpha-1}(3+y)\ge1+y,\qquad
 (3^{\alpha-1}-4^{\alpha-1})(3+y)<3^{\alpha-1}.
\]
Thus there is no high vertex and equality holds in \eqref{eq Jflat}.

Suppose now that there is a high vertex and $(n-1)^{\alpha-1}\le1/2$. For high $i$, every neighbor $j$ can use $B_G(i,1)$. Since $(n-1)^{\alpha-1}>[1-(n-1)^{\alpha-1}]/(n-2)$, a positive descent satisfies
\begin{align}
 g_i-g_j
 &\le [1-(n-1)^{\alpha-1}]f_i-(n-1)^{\alpha-1}\sum_{w\sim i}f_w\notag\\
 &\le \frac{1-(n-1)^{\alpha-1}}{n-2}\sum_{w\sim i}(f_i-f_w)_+ .
 \label{eq:high-descent}
\end{align}
This comparison is strict if $f$ is positive at two or more vertices. Indeed a positive neighbor makes the second step strict. If only $i,i^*$ are positive, omitting a vertex outside $\{i,i^*,j\}$ improves the first step.

For finite $p$, convexity and the $n-2$ possible descents from $i$ give
\[
 \sum_{j\sim i}(g_i-g_j)_+^p\le
 [1-(n-1)^{\alpha-1}]^p\sum_{w\sim i}(f_i-f_w)_+^p.
\]
A low vertex can descend only to $1$, with $\gamma\le(n-1)^{\alpha-1}f_2\le[1-(n-1)^{\alpha-1}]f_i$. Thus the same estimate holds there. Summing counts each nonzero difference once, at its higher endpoint, including edges with both endpoints high.

For $q=\infty$, bound the mean in \eqref{eq:high-descent} by $(n-2)^{-1/p}\Var_p(f)$ and use \eqref{eq Jflat} for the low vertices. We obtain
\[
 \Var_\infty(g)\le[1-(n-1)^{\alpha-1}](n-2)^{-1/p}\Var_p(f).
\]
Both endpoint estimates are strict when the support has at least two points, since some edge joins a high vertex to a low vertex. For $p<q<\infty$ use $\Var_q(g)\le\Var_p(g)^{p/q}\Var_\infty(g)^{1-p/q}$.

It remains to consider the case where a high vertex exists and $(n-1)^{\alpha-1}>1/2$.
There is only one high vertex $i$. By \eqref{eq Jball} and the triangle inequality,
\[
 \Var_q(g)\le(n-2)^{1/q}(f_i-m_*+\gamma).
\]
As $f_2\le(\sigma_f-f_i)/(n-2)$,
\begin{align*}
 f_i-m_*+\gamma
 &\le [1-(n-1)^{\alpha-1}] f_i
       -(n-1)^{\alpha-1}\frac{n-3}{n-2}(\sigma_f-f_i)\\
 &\le \frac{1-(n-1)^{\alpha-1}}{n-2}\sum_{w\sim i}(f_i-f_w)_+ .
\end{align*}
The last comparison is strict if $\sigma_f>f_i$ since $(n-2)(n-1)^{\alpha-1}>1$.
H\"older bounds the mean on the right by $(n-2)^{-1/p}\Var_p(f)$, giving \eqref{equ 5-1} as the upper bound.

Finally, adding $a>0$ to a point mass decreases every nonzero drop strictly.
For the second family on $J_4$ we have $\gamma=m_*-m_{\alpha,f}$ before the addition, so $\gamma(a)<\gamma$. Thus no positive shift gives further extremizers.
\end{proof}

Suppose $0<q<1$ and there are no high vertices. For every $0<\alpha<1$, \eqref{eq Jflat} with $p=1$ and \eqref{eq Jcut} then give
\begin{equation}\label{eq Jnohigh}
 \begin{aligned}
 \Var_q(g)=(n-2)^{1/q}\gamma
 &<[1-(n-1)^{\alpha-1}](n-2)^{1/q-1}\Var_1(f)\\
 &\le[1-(n-1)^{\alpha-1}]\Var_q(f)
 \end{aligned}
\end{equation}
for nonconstant $f$ with $f_1=0$.

\begin{lem}\label{lem Jsmall}
Let $n\ge4$ be even, $0<\alpha<1$, $(n-1)^{\alpha-1}\le1/2$ and $0<q<1$.
For $f_1=0$ one has
\[
 \Var_q(g)\le[1-(n-1)^{\alpha-1}]\Var_q(f),
\]
strictly for functions supported on at least two vertices.
\end{lem}

\begin{proof}
A point mass gives equality by \eqref{equ 5-1}. In view of \eqref{eq Jnohigh} we may assume that there is a high vertex and $f$ is positive at two or more vertices. Let $t=(n-1)^{1-\alpha}-1$, so $1\le t<n-2$ and $m_*=\sigma_f/(t+1)$. For each edge write
\[
 u_{ij}=\frac{t+1}{t}|g_i-g_j|,\qquad v_{ij}=|f_i-f_j|.
\]
It suffices to prove $\sum_{\{i,j\}\in E}(u_{ij}^q-v_{ij}^q)<0$.

First fix a high vertex $i$. Let $w=(1+1/t)(f_i-\min_{j\sim i}g_j)$. At least one of $1,2$ is adjacent to $i$, so $w>0$. For each neighbor we may omit a vertex distinct from that neighbor, $i$ and a second positive vertex. Thus $\min_{j\sim i}g_j> f_i/(t+1)$, giving $w<f_i$. Using $B_G(i,1)$ at each neighbor also gives
\[
 \sum_{j\in B_G(i,1)} f_j\le(t+1)f_i-tw,\qquad
 \sum_{j\sim i}(f_i-f_j-w)\ge(n-2-t)(f_i-w)>0.
\]
Every high neighbor contributes a negative term since $f_i-f_j<f_i-m_*\le w$. For the $k$ neighbors with $f_j>f_i$ let $x_j=f_j-f_i$ and $X=\sum x_j$. It follows that
\[
 \sum_{\substack{j\sim i\\ f_j\le m_*}}(v_{ij}-w)_+>X+kw.
\]
On these low neighbors $u_{ij}\le w$. The function $a\mapsto(w+a)^q-w^q$ is increasing and subadditive on $[0,\infty)$ by concavity. Hence
\[
 \sum_{\substack{j\sim i\\ f_j\le m_*}}(v_{ij}^q-u_{ij}^q)_+
 >[X+(k+1)w]^q-w^q .
\]
For $k=0$ this is already a strict gain. For $k\ge1$ the right side is at least $[(k+1)^q-1](X/k)^q$. If $w\le X/k$, use that $(X+w)^q-w^q$ decreases in $w$. If $w\ge X/k$, drop $X$.

Since $(k+1)m_*<\sigma_f$, we have $k<t$. On the edges to higher vertices the total excess is
\begin{align*}
 [(1+1/t)^q-1]\sum x_j^q
 &\le k[(1+1/k)^q-1](X/k)^q\\
 &\le [(k+1)^q-1](X/k)^q .
\end{align*}
Indeed $k[(1+1/k)^q-1]\le k[(k+1)^q-k^q]\le(k+1)^q-1$ by the decrease of successive increments of $s^q$. This accounts for each edge between unequal high vertices once, at its smaller endpoint.

It remains to estimate positive excesses on edges from high to low vertices. For high $i$ adjacent to $1$,
\[
 u_{i1}\le f_i-\frac{\sigma_f-f_i-f_2}{t}\le f_i=v_{i1}.
\]
Fix a low $j\ne1$. Let $I$ consist of its high neighbors with $u_{ij}>v_{ij}$ and assume $k=|I|\ge1$. As in~\cite[Lemma~5.2]{Ord}, for $i\in I$ let
\[
 a_i=t(u_{ij}-v_{ij})=v_{ij}-[\sigma_f-(t+1)f_j]\le v_{ij}.
\]
Subtracting the nonnegative bracket just once gives
\begin{align*}
 0<\sum_{i\in I}a_i
 &\le (t+1-k)f_j-\sum_{w\notin I}f_w\\
 &\le (t-k)f_j-(n-2-k)f_2
 \le (t-k)(f_j-f_2).
\end{align*}
In particular $k<t$ and $f_j>f_2$. The tangent inequality gives
\begin{equation}\label{eq Jloss}
 \sum_{i\in I}(u_{ij}^q-v_{ij}^q)
 \le\frac qt\sum_{i\in I}a_i^q
 \le\frac qt k^{1-q}(t-k)^q(f_j-f_2)^q .
\end{equation}
Here $a_i v_{ij}^{q-1}\le a_i^q$.

If $j=1^*$, then $j\ne2$. On $\{j,2\}$, $v_{j2}^q-u_{j2}^q=(f_j-f_2)^q$, which exceeds the bound in \eqref{eq Jloss} since $k^{1-q}(t-k)^q<t$. If $j\sim1$, use $\{j,1\}$. Since $n-2-k\ge1$, the estimate for $\sum a_i$ gives $f_2\le(t-k)f_j$. Together with $f_2\le f_j$ this yields
\[
 t f_j-f_2\ge\max\{k,t-k\} f_j\ge k^{1-q}(t-k)^q f_j .
\]
As $u_{j1}\le f_2/t$, concavity gives
\[
 v_{j1}^q-u_{j1}^q\ge q f_j^{q-1}(f_j-f_2/t)
 \ge \frac qt k^{1-q}(t-k)^q f_j^q .
\]
These edges are distinct. All unused edges between low vertices satisfy $u_{ij}\le v_{ij}$ by \eqref{eq Jball}.

On edges joining high and low vertices, the first comparison used only terms with $v_{ij}>u_{ij}$ and the second only those with $u_{ij}>v_{ij}$. No term was counted twice, and the first comparison was strict.
\end{proof}

\Needspace{10\baselineskip}
\begin{thm}\label{thm 5-2}
Let $n\ge4$ be even, $0<\alpha<1$ and $0<p\le q<1$.
\begin{enumerate}[label=\textup{(\roman*)},leftmargin=*,itemsep=4pt]
\item If $(n-1)^{\alpha-1}\le1/2$, then $\C_{\alpha,J_n;p,q}$ equals \eqref{equ 5-1}. The extremizers are precisely the positive multiples of point masses.
\item If $(n-1)^{\alpha-1}>1/2$, every extremizer has, up to scaling and labeling, the form
\[
 f_1=0,\qquad f_i=1,\qquad f_j=u\quad(j\notin\{1,i\}),
\]
where $0\le u\le1$. Let $\varepsilon=0$ if $i=1^*$ and $\varepsilon=1$ if $i\sim1$.
On edges from $i$ and $1$ to the remaining vertices, the absolute differences of $g$ are, respectively,
\begin{align*}
 U(u)&=[1-(n-1)^{\alpha-1}(1+(n-2)u)]_+,\\
 W(u)&=\min\{(n-1)^{\alpha-1}u,\,
 [(n-1)^{\alpha-1}-n^{\alpha-1}](1+(n-2)u)\}.
\end{align*}
Then, with $U=U(u)$ and $W=W(u)$,
\[
 \C_{\alpha,J_n;p,q}
 =\max_{\substack{\varepsilon\in\{0,1\}\\0\le u\le1}}
 \frac{\big[(n-2-\varepsilon)(U^q+W^q)+\varepsilon(U+W)^q\big]^{1/q}}
 {\big[(n-2-\varepsilon)((1-u)^p+u^p)+\varepsilon\big]^{1/p}} .
\]
The extremizers correspond exactly to the maximizing pairs $(\varepsilon,u)$. For $p=q$ every such pair has $\varepsilon=0$, and the sharp constant is strictly greater than \eqref{equ 5-1}.
\end{enumerate}
\end{thm}

\begin{proof}
We first take $f_1=0$. For \textup{(i)}, Lemma~\ref{lem Jsmall} and \eqref{eq Jcut} give
\[
 \Var_q(g)\le[1-(n-1)^{\alpha-1}]\Var_q(f)
 \le[1-(n-1)^{\alpha-1}](n-2)^{1/q-1/p}\Var_p(f),
\]
with equality precisely for positive multiples of point masses.

For \textup{(ii)}, take $f$ of the stated form. Here $\sigma_f=1+(n-2)u$, so \eqref{eq Jball} gives $g_i=m_*+U$, $g_1=m_*-W$ and $g_j=m_*$ elsewhere. Each of $i,1$ has $n-2-\varepsilon$ edges to the remaining vertices. On these edges the differences for $f$ are $1-u$ and $u$. If $i\sim1$, the edge $\{i,1\}$ contributes $1$ for $f$ and $U+W$ for $g$. This gives the stated quotient. The quotient is continuous on $[0,1]$ and at $u=0$ equals \eqref{equ 5-1}.

If there is no high vertex, \eqref{eq Jnohigh} and \eqref{eq Jcut} give a quotient strictly below \eqref{equ 5-1}. Otherwise there is exactly one high vertex $i$, since $m_*>\sigma_f/2$. Scale so that $f_i=1$ and let $u=f_2$. The other $n-2$ values have sum less than one. Each therefore lies in $[u,1-u]$, since there are at least two of them.

We compare $f$ with the function obtained by replacing all intermediate values by $u$. For the denominator, at any common neighbor $j$ of $i,1$, concavity on $[u,1-u]$ yields
\begin{equation}\label{eq Jpair}
 (1-f_j)^p+f_j^p\ge (1-u)^p+u^p.
\end{equation}
If $i=1^*$, \eqref{eq Jpair} applies to $n-2$ paths $(i,j,1)$. If $i\sim1$, there are $n-4$ such paths. Include also $(i,1^*,i^*,1)$ and $(i,1)$. On the longer path,
\[
 (1-f_{1^*})^p+|f_{1^*}-f_{i^*}|^p+f_{i^*}^p
 \ge (1-f_{i^*})^p+f_{i^*}^p\ge(1-u)^p+u^p.
\]
These paths are edge-disjoint. Including the direct edge when present gives
\[
 \Var_p(f)^p\ge(n-2-\varepsilon)((1-u)^p+u^p)+\varepsilon.
\]

For the numerator let $z=\sigma_f$ and $v=1-(n-1)^{\alpha-1}z>0$. By \eqref{eq Jball} all vertices other than $1,i$ have the same maximal value. Thus
\[
 \Var_q(g)^q=(n-2-\varepsilon)(v^q+\gamma^q)+\varepsilon(v+\gamma)^q .
\]
For fixed $u$, both $v+\gamma$ and $v^q+\gamma^q$ decrease strictly with $z$ while $v>0$. Indeed,
\[
 v+\gamma=1-\max\{(n-1)^{\alpha-1}(z-u),\, n^{\alpha-1}z\}.
\]
For $v^q+\gamma^q$ this is immediate when $\gamma=(n-1)^{\alpha-1}u$ is constant. On the other branch,
\[
 \frac1q\frac{d}{dz}(v^q+\gamma^q)
 =-(n-1)^{\alpha-1}v^{q-1}
 +[(n-1)^{\alpha-1}-n^{\alpha-1}]^q z^{q-1}<0,
\]
since $0<v<1/2<(n-1)^{\alpha-1}z$ and $q-1<0$. Hence the numerator is largest at $z=1+(n-2)u$, where $v=U$ and $\gamma=W$. This requires every intermediate value to equal $u$.

In both parts any extremizer with minimum zero has a unique high vertex. Adding a positive constant strictly decreases a difference from this vertex to a low neighbor by the shift formula following \eqref{eq Jball}. This excludes positive shifts.

Finally take $p=q$ in \textup{(ii)}. For $\varepsilon=0$ and $u\downarrow0$,
\begin{align*}
 \frac{U^q+W^q}{(1-u)^q+u^q}
 &=[1-(n-1)^{\alpha-1}]^q\\
 &\quad+\big[(n-1)^{q(\alpha-1)}-[1-(n-1)^{\alpha-1}]^q\big]u^q+o(u^q).
\end{align*}
Indeed $W=(n-1)^{\alpha-1}u$ for small $u$ and $u=o(u^q)$. The coefficient of $u^q$ is positive, so the maximum exceeds the point mass value. For $\varepsilon=1$ the $q$th power of the quotient is a weighted mean of the fraction on the left and $(U+W)^q$. At a maximizing pair $i$ is high, so $U+W\le1-(n-1)^{\alpha-1}$. The direct edge therefore precludes equality.\qedhere
\end{proof}

\Needspace{7\baselineskip}
In particular, the diagonal constant on $J_n$ is strictly less than one for every $0<p\le\infty$.
For $p\ge1$ use Theorem~\ref{thm 5-1} and
$4(3^{\alpha-1}-4^{\alpha-1})<3^{\alpha-1}$.
For $p<1$ the only additional case is \textup{(ii)} above, where one can take $\varepsilon=0$ and
$U(u)\le1-u$, $W(u)\le u$, with at least one strict inequality.
Together with \eqref{eq:complete-known} and the observation following Theorem~\ref{thm:switch}, this identifies all graphs with bounded diagonal constants as $p\downarrow0$ when $n^{1-\alpha}\ge n-1$.

\section{Sharp constants and extremizers on star graphs}\label{sec 6}

Throughout this section $n\ge4$, $0<\alpha<1$ and the star $S_n$ has center $0$ and leaves $1,\ldots,n-1$.
Write $x=f(0)$, $\xi_i=f(i)-x$, $g=\widetilde M_{\alpha,S_n}f$ and $\eta_i=|g(i)-g(0)|$.
The balls are the singletons, the center--leaf pairs and $V$. Thus
\begin{equation}\label{equ 6-1}
 \begin{aligned}
 g_0&=\max\{x,\,2^{\alpha-1}(2x+\max_i\xi_i),\,m_{\alpha,f}\},\\
 g_i&=\max\{x+\xi_i,\,2^{\alpha-1}(2x+\xi_i),\,m_{\alpha,f}\}.
 \end{aligned}
\end{equation}
As in the centered case~\cite{LuZ}, use the vectors of edge differences
\[
 \boldsymbol\xi=(\xi_i)_{i=1}^{n-1},\qquad
 \boldsymbol\eta=(\eta_i)_{i=1}^{n-1},\qquad
 \frac{\Var_q(g)}{\Var_p(f)}=\frac{\|\boldsymbol\eta\|_q}{\|\boldsymbol\xi\|_p}
 \quad(\Var_p(f)>0).
\]

\begin{thm}\label{thm 6-1}
Let $n\ge4$, $0<\alpha<1$ and $0<p\le1$, $p\le q\le\infty$.
Then
\[
 \C_{\alpha,S_n;p,q}=
 \begin{cases}
 \big[(1-2^{\alpha-1})^q+(n-2)(2^{\alpha-1}-n^{\alpha-1})^q\big]^{1/q},&q<\infty,\\[3pt]
 \max\{1-2^{\alpha-1},\,2^{\alpha-1}-n^{\alpha-1}\},&q=\infty .
 \end{cases}
\]
The extremizers are precisely the positive multiples of indicators of single leaves.
\end{thm}

\begin{proof}
The indicator of one leaf gives the lower bound, since the maximal values at that leaf, the center and the other leaves are $1$, $2^{\alpha-1}$ and $n^{\alpha-1}$, respectively.

To prove the upper bound we estimate rises $g_i>g_0$ and falls $g_i<g_0$ separately. For a related estimate on each edge see~\cite[Eq.~(4.14)]{LLW}.
Both the pair and $V$ contain the center. Thus a rise can only come from the singleton, and subtracting the pair average gives
\begin{equation}\label{eq rise}
 (g_i-g_0)_+\le[(1-2^{\alpha-1})\xi_i-(2^\alpha-1)x]_+ .
\end{equation}

If the whole graph gives $g_0$, there are no falls.
If $g_0=x$, then $f_i\le x$ and the pair at $i$ gives
\[
 0\le g_0-g_i\le (1-2^{\alpha-1})(x-f_i)-(2^\alpha-1)f_i .
\]
In either case $\|\boldsymbol\xi\|_q\le\|\boldsymbol\xi\|_p$ gives a quotient at most $1-2^{\alpha-1}$.
For $q=\infty$ equality in \eqref{eq rise} at that ratio requires $x=0$ and just one nonzero increment.
In the case $g_0=x$ it would require all but one increment to vanish, which is impossible since a leaf of value $x>0$ would give $2^\alpha x>x$ at the center.

Suppose a pair realizes $g_0$, and label its leaf $1$.
At most $n-2$ edges can fall.
Let $z=\xi_1$ and $u=(n-2)^{-1}\sum_{i=2}^{n-1}(-\xi_i)_+\le x$.
Since $\sigma_f\ge nx+z-(n-2)u$, every fall is at most
\begin{align*}
 g_0-m_{\alpha,f}
 &\le(2^{\alpha-1}-n^{\alpha-1})z-(n^\alpha-2^\alpha)x
                      +(n-2)n^{\alpha-1}u\\
 &\le(2^{\alpha-1}-n^{\alpha-1})(z+2u)
 \le (2^{\alpha-1}-n^{\alpha-1})\|\boldsymbol\xi\|_p .
\end{align*}
For the second inequality replace $x$ by $u\le x$ in the term with negative coefficient. For the last use
\[
 z+2u\le |z|+\frac{2}{n-2}\sum_{i=2}^{n-1}|\xi_i|
 \le\|\boldsymbol\xi\|_1\le\|\boldsymbol\xi\|_p .
\]
By \eqref{eq rise} the $q$-norm of all rises is at most
$(1-2^{\alpha-1})\|\boldsymbol\xi\|_p$.
Together the two estimates give the asserted upper bound.

We finally examine equality.
For finite $q$, the rises must contribute $(1-2^{\alpha-1})^q\|\boldsymbol\xi\|_p^q$ and all $n-2$ falls must be maximal. A positive rise is strictly smaller than $(1-2^{\alpha-1})|\xi_i|$ if $x>0$, so $x=0$. Any second positive leaf would now give $m_{\alpha,f}>n^{\alpha-1}z$, making every fall strictly smaller than its bound.

For $q=\infty$ a maximizing rise forces $x=0$ and $|\xi_i|=\|\boldsymbol\xi\|_p$, hence a single nonzero leaf.
A maximizing fall requires $n>4$, since
$2^{\alpha-1}-4^{\alpha-1}=2^{\alpha-1}(1-2^{\alpha-1})$.
Then $2/(n-2)<1$, so equality requires $u=x=0$ and all other increments zero.
\end{proof}

\Needspace{9\baselineskip}
For $1<p<\infty$ we first determine the position of the leaf values relative to the center.

\begin{lem}\label{lem 6-1}
Let $n\ge4$, $0<\alpha<1$ and $1<p<\infty$, $p\le q\le\infty$. Every extremizer on $S_n$ has exactly one leaf above the center. Up to a permutation of leaves, write
\begin{equation}\label{eq star-values}
 f_0=x,\quad f_1=x+z,\quad f_i=x-t_i\quad(2\le i\le n-1),
 \qquad z>0,\quad 0\le t_i\le x .
\end{equation}
The pair at leaf $1$ realizes $g_0$. Its edge difference and those at the remaining leaves~are
\begin{equation}\label{eq:star-differences}
 \begin{aligned}
 \eta_1&=[(1-2^{\alpha-1})z-(2^\alpha-1)x]_+,\\
 \eta_i&=\min\{2^{\alpha-1}(z+t_i),Q\},\\
 Q&=(2^{\alpha-1}-n^{\alpha-1})z-(n^\alpha-2^\alpha)x
        +n^{\alpha-1}\sum_{i=2}^{n-1}t_i .
 \end{aligned}
\end{equation}
Here and below $i$ in a sum over $t_i$ runs from $2$ to $n-1$. We call leaf $1$ high and the others low.
Replacing $x$ by $\max_{i\ge2}t_i$ preserves extremality and leaves at least one low leaf of value zero. Call the resulting function \emph{reduced}.

For finite $q$, all extremizers are recovered from the reduced ones by allowing a common addition $a>0$ exactly when
\begin{equation}\label{eq shift}
 \eta_1=0,\qquad (n^\alpha-2^\alpha)a\le Q-2^{\alpha-1}(z+x)
\end{equation}
at the reduced function.
\end{lem}

\begin{proof}
For finite $q$ a leaf indicator gives strictly more than $1-2^{\alpha-1}$.
For $q=\infty$ it gives at least that value, and a rise can attain it only for a leaf indicator, by \eqref{eq rise} and $\|\boldsymbol\xi\|_\infty\le\|\boldsymbol\xi\|_p$.

If $g_0$ comes from $V$ or from $\{0\}$, the corresponding estimates in the proof of Theorem~\ref{thm 6-1} give
\[
 \|\boldsymbol\eta\|_q\le (1-2^{\alpha-1})\|\boldsymbol\xi\|_q
 \le (1-2^{\alpha-1})\|\boldsymbol\xi\|_p .
\]
In the singleton case equality at $q=\infty$ forces a single nonzero increment. Any unchanged leaf then gives a pair of value $2^\alpha x>x$, since $g_0=x>0$. Thus, apart from a leaf indicator, an extremizer requires a highest pair at the center and a strict fall from it.

Suppose two or more increments are positive. Replace a largest one by
$z=\|((\xi_i)_+)_i\|_p$ and all other positive increments by zero.
The denominator is unchanged. The highest pair increases strictly and the whole-graph average does not increase since $z\le\sum_i(\xi_i)_+$.
Each old fall increases strictly, as the value at its leaf cannot increase.
The new high edge also accounts for all old rises.
Indeed, for $\boldsymbol v=((1-2^{\alpha-1})(\xi_i)_+)_i$ and $b=(2^\alpha-1)x$, \eqref{eq rise} gives
\[
 \|((g_i-g_0)_+)_i\|_q\le\|((v_i-b)_+)_i\|_p\le(\|\boldsymbol v\|_p-b)_+ .
\]
For the last inequality, if $r=\|((v_i-b)_+)_i\|_p>0$, then
$v_i\ge(1+b/r)(v_i-b)_+$ for every $i$.
The right side of the display is the new high difference, on an edge distinct from all old falls. This contradicts maximality, including at $q=\infty$ where a fall must attain the norm.

If all increments are nonpositive, raise a highest leaf to $x$.
Its own difference for $g$ stays zero and no fall decreases, since the pair grows faster than the whole-graph average. If the increment was negative the denominator decreases strictly.
If it was zero, raise the leaf by $\varepsilon>0$.
For small $\varepsilon$ every existing fall increases by at least $(2^{\alpha-1}-n^{\alpha-1})\varepsilon$, while the $p$th power of the denominator increases only by $\varepsilon^p$.
This again improves the ratio.

For \eqref{eq star-values} a low leaf's pair dominates its singleton.
Subtracting the two remaining candidates in \eqref{equ 6-1} from $2^{\alpha-1}(2x+z)$ gives \eqref{eq:star-differences}.
Decreasing $x$ with $z,t_i$ fixed leaves $\Var_p(f)$ unchanged. It increases $Q$ and preserves the maximizing pair at the center, since $2^{\alpha-1}(2x+z)>x$. No difference of $g$ decreases.

Conversely, an extremizer obtained by adding $a>0$ must still have a maximizing pair at the center. The addition decreases the expression inside the positive part by $(2^\alpha-1)a$ and decreases $Q$ by $(n^\alpha-2^\alpha)a$. For finite $q$ every difference must be preserved.
The high difference must therefore be zero, and the new $Q$ must dominate the largest pair difference $2^{\alpha-1}(z+x)$.
These two requirements are also sufficient and give exactly \eqref{eq shift}.
\end{proof}

For the comparison of a pair with $V$, let
\[
 R=\frac{2^{\alpha-1}}{n^{\alpha-1}}=(n/2)^{1-\alpha}.
\]
The difference between the two bounds for the largest fall in~\eqref{eq:star-differences} is
\[
 Q-2^{\alpha-1}(z+x)=n^{\alpha-1}\left[\sum_{i=2}^{n-1}t_i-z-(n-R)x\right].
\]

\begin{lem}\label{lem star-constraint}
If some low leaf has positive value at a reduced extremizer with $1<p\le q<\infty$, then
\begin{equation}\label{eq budget}
 \sum_{i=2}^{n-1}t_i\ge z+(n-R)x,\qquad
 \eta_i=2^{\alpha-1}(z+t_i),\qquad t_i>0\quad(2\le i\le n-1).
\end{equation}
The center also satisfies
\begin{equation}\label{eq xbound}
 x<z .
\end{equation}
\end{lem}
\begin{proof}
Let $k$ be the number of $t_i=x$, so $1\le k<n-2$.
If $Q<2^{\alpha-1}(z+x)$, decrease $x$ and the $k$ largest $t_i$ by $\varepsilon$ and increase all other $t_i$ by $k\varepsilon/(n-2-k)$.
For small $\varepsilon>0$ the sum is unchanged, $Q$ increases, and the largest $k$ differences still equal $Q$.
No other difference decreases, whereas the derivative of the denominator to the power $p$ is
\[
 -pkx^{p-1}+\frac{pk}{n-2-k}\sum_{t_i<x}t_i^{p-1}<0 .
\]
Thus $Q\ge2^{\alpha-1}(z+x)$, equivalent to the sum constraint in \eqref{eq budget}.
If $t_i=0$, then $2^{\alpha-1}z<Q$. Increasing this $t_i$ by $\varepsilon$ increases its $\eta_i$ by $2^{\alpha-1}\varepsilon$ for small $\varepsilon>0$, decreases no other $\eta_j$ and adds only $\varepsilon^p$ to $\Var_p(f)^p$. Hence $t_i>0$.

To prove \eqref{eq xbound}, suppose $x\ge z$. Fix an index $h$ with $t_h<x$.
Keep the highest leaf fixed by replacing $x,z$ by $x-\varepsilon,z+\varepsilon$.
Decrease the $k$ copies of $x$ among the $t_i$ by $\varepsilon$ and increase $t_h$ by $(k-1)\varepsilon$.
For small $\varepsilon>0$ each new $t_i$ belongs to $[0,x-\varepsilon]$.
The left side of the sum constraint in \eqref{eq budget} decreases by $\varepsilon$, the right side by $(n-R-1)\varepsilon$.
Since $R<n/2\le n-2$, the constraint is preserved, even if it was an equality.

On the $k$ zero leaves the differences of $g$ stay fixed. On every other low leaf they increase to first order, since $z+t_i$ increases. The high difference cannot decrease.
On the other hand the right derivative of $\Var_p(f)^p$ is
\[
 p\big[z^{p-1}-kx^{p-1}+(k-1)t_h^{p-1}\big]
 \le p(z^{p-1}-x^{p-1})\le0 .
\]
The quotient therefore has positive right derivative, a contradiction.
\end{proof}

We now determine when an extremizer can be chosen with all but one leaf equal to zero.

For $t\ge0$ let $F_t(0)=t$, $F_t(1)=1+t$ and $F_t(i)=0$ for $2\le i\le n-1$.
For $1<p\le q<\infty$ define
\begin{equation}\label{eq simplefamily}
 \begin{aligned}
 H(t)&=[1-2^{\alpha-1}-(2^\alpha-1)t]_+,\\
 L(t)&=\min\{2^{\alpha-1}(1+t),\,(2^{\alpha-1}-n^{\alpha-1})(1+2t)\},\\
 \mathcal R_{p,q}(t)&=\frac{[H(t)^q+(n-2)L(t)^q]^{1/q}}{[1+(n-2)t^p]^{1/p}},\\
 t_0&=\left(\frac{2}{n-2}\right)^{1/(p-1)},\qquad
 \Gamma_{p,q}=\max_{0\le t\le t_0}\mathcal R_{p,q}(t).
 \end{aligned}
\end{equation}
Both $H(t)$ and $L(t)$ are attained by the same $F_t$. Indeed, by~\eqref{equ 6-1},
\[
 \begin{aligned}
 g_0&=2^{\alpha-1}(1+2t),\\
 g_1-g_0&=\max\{1+t,g_0\}-g_0=H(t),\\
 g_0-g_i&=g_0-\max\{2^{\alpha-1}t,n^{\alpha-1}(1+2t)\}=L(t)
     \quad(2\le i\le n-1).
 \end{aligned}
\]
Thus $\mathcal R_{p,q}(t)$ is its variation quotient.
This quotient decreases strictly for $t>t_0$, since $H$ is nonincreasing and
\begin{equation}\label{eq scalar-derivative}
 \frac{d}{dt}\frac{1+ct}{[1+(n-2)t^p]^{1/p}}
 =\frac{c-(n-2)t^{p-1}}{[1+(n-2)t^p]^{1+1/p}}
 \qquad(c=1,2).
\end{equation}

\begin{thm}\label{thm 6-2}
Let $n\ge4$, $0<\alpha<1$, $1<p\le q<\infty$ and $R=(n/2)^{1-\alpha}$.
If at least one of the following inequalities holds,
\begin{equation}\label{eq simple-range}
 (R-2)_+^{p-1}\le n-1-R,\qquad
 q\le 2p-1 ,
\end{equation}
then $\C_{\alpha,S_n;p,q}=\Gamma_{p,q}$.
The reduced extremizers are exactly the functions $F_t$ for maximizing $t$ in \eqref{eq simplefamily}, up to positive multiples and leaf permutations.
Use \eqref{eq shift} for all possible common additions.

In particular the formula holds for every finite $q\ge p$ if $1<p\le2$ or $R\le3$. It also holds on the whole diagonal $1<p=q<\infty$.
If
\begin{equation}\label{eq:whole-graph}
 R\le 2+\big((n-2)/2\big)^{1/(p-1)},
\end{equation}
then $L(t)=(2^{\alpha-1}-n^{\alpha-1})(1+2t)$ on $[0,t_0]$ and no positive addition is possible.
\end{thm}
\begin{proof}
Suppose a reduced extremizer has a positive low leaf.
By Lemma~\ref{lem star-constraint} all low differences are pair differences.
In particular $(n-2)x\ge z+(n-R)x$ and $R>2$.

Assume first that $(R-2)_+^{p-1}\le n-1-R$.
Normalize the high leaf to one, so $z=1-x$.
A zero leaf has pair value $2^{\alpha-1}x$ at least the whole-graph average.
Writing $y_i$ for the low leaf values gives
\[
 \sum_i y_i\le(R-1)x-1,\qquad x\ge a:=1/(R-1).
\]
Set aside one zero leaf. The remaining $n-3$ low differences have sum at least
$(n-3)x-\sum_i y_i\ge1+(n-2-R)x$. Hence convexity gives
\[
 \Var_p(f)^p\ge
 (1-x)^p+x^p+(n-3)\left(\frac{1+(n-2-R)x}{n-3}\right)^p=:\Psi(x).
\]
The displayed mean is positive since $R<n/2\le n-2$.
The function $\Psi$ is strictly convex and
\[
 \Psi'(a)/p=-(1-a)^{p-1}+(n-1-R)a^{p-1}\ge0 .
\]
Consequently $\Psi(x)>\Psi(a)$ for $x>a$.
The high difference $[1-2^{\alpha-1}(1+x)]_+$ cannot increase with $x$, and every low difference is at most $2^{\alpha-1}$.
All these upper bounds at $a$, as well as $\Psi(a)$, are attained by taking center $a$, high leaf one and every other leaf zero.
A positive low leaf requires $x>a$, a contradiction.

We next use the alternative hypothesis $q\le2p-1$.
Return to \eqref{eq star-values} and take $w=\bigl(\frac{\sum_i t_i^p}{n-2}\bigr)^{1/p}$.
Then $w<x$ and $\sum_i t_i\le(n-2)w$.
If $q\le 2p-1$, then $(q-p)x\le(p-1)x<(p-1)z$ by \eqref{eq xbound}.
Thus $v\mapsto(z+v^{1/p})^q$ is strictly concave on $[0,x^p]$.
Indeed at $v=d^p$ its derivative is $(q/p)(z+d)^{q-1}/d^{p-1}$,
whose logarithmic derivative in $d$ is
\[
 \frac{(q-p)d-(p-1)z}{d(z+d)}<0\qquad(0<d<x).
\]
Since the $t_i$ are unequal, Jensen's inequality gives the first strict bound below. The second follows from $w<x$ and the formula for $Q$ in~\eqref{eq:star-differences}.
\begin{align*}
 \left(\frac{\sum_{i=2}^{n-1}\eta_i^q}{n-2}\right)^{1/q}
 &< 2^{\alpha-1}(z+w),\\
 Q&<(2^{\alpha-1}-n^{\alpha-1})z+
       [2^\alpha-n^\alpha+(n-2)n^{\alpha-1}]w\\
  &=(2^{\alpha-1}-n^{\alpha-1})(z+2w).
\end{align*}
With center $w$, high leaf $z+w$ and all other leaves zero, each low difference equals the smaller of the two bounds.
The high difference does not decrease and the denominator is unchanged.
This again contradicts maximality.

Hence every reduced extremizer has all low leaves zero.
Scaling to $z=1$ gives precisely \eqref{eq simplefamily}.
Finally $n-1-R>(n-2)/2$.
Thus \eqref{eq:whole-graph} implies the first comparison in \eqref{eq simple-range}, and holds whenever $p\le2$ or $R\le3$.
It gives $(R-2)t\le1$ for $t\le t_0$, exactly the condition that the whole graph dominates each zero leaf's pair.
This also excludes a positive addition by \eqref{eq shift}.
\end{proof}

\Needspace{10\baselineskip}
At the quadratic exponent the maximization in \eqref{eq simplefamily} is explicit.

\begin{cor}\label{cor:quadratic-star}
For $n\ge4$ and $0<\alpha<1$ let
\[
 \psi_{\alpha,n}=(1-2^{\alpha-1})^2+
 (n+2)(2^{\alpha-1}-n^{\alpha-1})^2+\frac{(2^\alpha-1)^2}{n-2}.
\]
Then
\[
 \C_{\alpha,S_n;2,2}^2=
 \begin{cases}
 \dfrac{\psi_{\alpha,n}+\sqrt{\psi_{\alpha,n}^2-4(2^{\alpha-1}-n^{\alpha-1})^2}}{2},
                  &2^{\alpha-1}< n/(n+2),\\[4pt]
 (n+2)(2^{\alpha-1}-n^{\alpha-1})^2,&2^{\alpha-1}\ge n/(n+2).
 \end{cases}
\]
Up to positive scaling and leaf permutations the unique extremizer is $F_t$, where
\begin{equation}\label{eq opt-two}
 t=\begin{cases}
 \dfrac{2\C_{\alpha,S_n;2,2}^2-(1-2^{\alpha-1})}
 {(n-2)\C_{\alpha,S_n;2,2}^2-(2^\alpha-1)},
 &2^{\alpha-1}<n/(n+2),\\[6pt]
 2/(n-2),&2^{\alpha-1}\ge n/(n+2).
 \end{cases}
\end{equation}
\end{cor}
\begin{proof}
Now $t_0=2/(n-2)$ and \eqref{eq:whole-graph} holds. In particular there are no common additions.
We use $n^{\alpha-1}\le4^{\alpha-1}$, which gives
\[
 2^{\alpha-1}-n^{\alpha-1}\ge2^{\alpha-1}(1-2^{\alpha-1}).
\]

If $2^{\alpha-1}<n/(n+2)$, then $(n-2)(1-2^{\alpha-1})>2(2^\alpha-1)$, so $H(t_0)>0$.
Throughout $[0,t_0]$ the two differences are linear in $t$. In fact
\[
 \binom{H(t)}{\sqrt{n-2}\,L(t)}=
 \underbrace{\begin{pmatrix}
 1-2^{\alpha-1}&-(2^\alpha-1)/\sqrt{n-2}\\
 \sqrt{n-2}(2^{\alpha-1}-n^{\alpha-1})&2(2^{\alpha-1}-n^{\alpha-1})
 \end{pmatrix}}_{A}
 \binom{1}{\sqrt{n-2}\,t}.
\]
Thus $\mathcal R_{2,2}(t)^2$ is the Rayleigh quotient of $A^\top A$.
Its off-diagonal entry is positive,~since
\[
 2(n-2)(2^{\alpha-1}-n^{\alpha-1})^2
 \ge 2(n-2)2^{2\alpha-2}(1-2^{\alpha-1})^2
 >(1-2^{\alpha-1})(2^\alpha-1).
\]
Hence the quotient has positive derivative at zero. At $t_0$ the normalized low difference has derivative zero by~\eqref{eq scalar-derivative}, while the normalized high difference is positive and strictly decreasing.
The maximum is therefore interior. Only the larger eigenvalue has an eigenvector with both coordinates positive, so the maximizer is unique.
The trace of $A^\top A$ is $\psi_{\alpha,n}$ and its determinant is $(\det A)^2=(2^{\alpha-1}-n^{\alpha-1})^2$. This gives the first constant.
To find $t$, subtract $\sqrt{n-2}$ times the second row of the eigenvector equation from twice the first. Since the low terms cancel, we get
\[
 \C_{\alpha,S_n;2,2}^2[2-(n-2)t]=H(t)=H(t_0)+(2^\alpha-1)(t_0-t).
\]
Dividing by $t_0-t>0$ shows that $(n-2)\C_{\alpha,S_n;2,2}^2>2^\alpha-1$ and yields~\eqref{eq opt-two}.

If $2^{\alpha-1}\ge n/(n+2)$, then $H(t_0)=0$.
Since $H(0)<2(2^{\alpha-1}-n^{\alpha-1})$, convexity gives
\[
 H(t)\le(2^{\alpha-1}-n^{\alpha-1})[2-(n-2)t],
\]
strictly for $t<t_0$. The identity
\[
 [2-(n-2)t]^2+(n-2)(1+2t)^2=(n+2)[1+(n-2)t^2]
\]
gives the second constant with equality only at $t_0$.
\end{proof}

We turn to the remaining case $1<p\le q<\infty$ in which both inequalities in~\eqref{eq simple-range} fail.
Thus $p>2$, $2p-1<q<\infty$, $R>3$ and $n\ge7$.
We show that all positive low leaves but possibly one have the same value.
The exceptional value, when present, can be found from a strictly monotone equation.

For this range let
\[
 \mu=p-1,\qquad \nu=q-1,\qquad \theta=2^{1-\alpha}-1,\qquad
 \gamma=[\theta z-(1-\theta)x]_+ .
\]
Here $2^{\alpha-1}\gamma$ is the high difference in \eqref{eq:star-differences}.
For a reduced extremizer with a positive low leaf, the quotient on the region \eqref{eq budget} is
\begin{equation}\label{eq mixobj}
 2^{\alpha-1}\frac{A^{1/q}}{B^{1/p}},\qquad
 A=\gamma^q+\sum_i(z+t_i)^q,\qquad B=z^p+\sum_i t_i^p .
\end{equation}
Write $k$ for the number of zero leaves, so $k$ differences $t_i$ equal $x$. The other differences lie in $(0,x)$ and will be called interior differences.
For fixed $k$ let
\[
 j=n-3-k,\qquad c_k=n-k-R .
\]
There are $j+1$ interior differences, all strictly smaller than $x<z$ by \eqref{eq xbound}.

\begin{lem}\label{lem interior}
The interior differences of a reduced extremizer have one common value $u$, or two values $u<r$.
In the latter case $r$ occurs once, $c_k>0$ and
\begin{equation}\label{eq active}
 r+ju=z+c_kx .
\end{equation}
\end{lem}

\begin{proof}
Evaluate $K=B/A$ at the extremizer.
Along any line in the region \eqref{eq budget} through this point, with both signs of the parameter admissible, let $\ell=\log(A^{1/q}/B^{1/p})$.
At the maximum,
\[
 0=B\ell'=KA'/q-B'/p .
\]
If $B'=0$ then also $A'=0$, so the second derivative test reduces to
\[
 0\ge B\ell''=KA''/q-B''/p .
\]
These derivatives exist even at $\gamma=0$, since $q>2$.

For $d>0$ define $\omega(d)=K(z+d)^\nu-d^\mu$.
Changing two interior differences $d,e$ by $\varepsilon,-\varepsilon$ preserves their sum. Thus $0=B\ell'=\omega(d)-\omega(e)$.
Increasing $d$ alone is admissible for $\varepsilon>0$, so $B\ell'(0+)=\omega(d)\le0$.
Write $-\lambda$ for the common value, with $\lambda\ge0$.
If the constraint in \eqref{eq budget} is strict then $\lambda=0$.
The equation $\omega(d)=-\lambda$ has at most two positive roots. Indeed the derivative of
$[K(z+d)^\nu+\lambda]/d^\mu$ has the sign of
\[
 K(z+d)^{\nu-1}[(\nu-\mu)d-\mu z]-\mu\lambda .
\]
This is negative before the bracket vanishes and strictly increasing thereafter.
Thus for two roots $u<r$, $\omega'(u)<0$ and $\omega'(d)>0$ for $d\ge r$.
Indeed
\[
 \omega(d)+\lambda=d^\mu\left[\frac{K(z+d)^\nu+\lambda}{d^\mu}-1\right].
\]
For $d\ge r$ the bracket is nonnegative with strictly positive derivative.

We show that the larger of two distinct interior differences can occur only once.
If two of the differences were $r$, replace them by $r+\varepsilon$ and $r-\varepsilon$. Their sum is unchanged and both remain in $(0,x)$. Yet
\[
 B'=p(r^{p-1}-r^{p-1})=0,\qquad
 KA''/q-B''/p=2\omega'(r)>0,
\]
a contradiction.
If the constraint were strict, vary $r$ at speed one and $x$ together with its $k$ copies at speed $-r^\mu/(kx^\mu)$.
Then $B'=0$ and the second variation is at~least
\[
 \omega'(r)+k\omega'(x)\big[r^\mu/(kx^\mu)\big]^2>0,
\]
since the high term is convex. Thus $r$ occurs once and equality in \eqref{eq budget} gives \eqref{eq active}.

We next show that $\omega'(r)+\omega'(u)\ge0$.
Subtracting the root equations gives
\[
 K=\frac{r^\mu-u^\mu}{(z+r)^\nu-(z+u)^\nu}.
\]
For the ratios of the powers we have
\[
 X=\left(\frac{z+u}{z+r}\right)^\nu
 \le Y=\left(\frac{u}{r}\right)^\mu<1,
\]
since $Y=[K(z+u)^\nu+\lambda]/[K(z+r)^\nu+\lambda]$ and $\lambda\ge0$.
For $0<s,y<1$ let
\[
 \chi_s(y)=\frac{(1-y^s)(1+y^{1-s})}{s(1-y)}.
\]
Substitution for $K$ and division by the secant slope give
\begin{equation}\label{eq phi}
 \frac{r-u}{r^\mu-u^\mu}\big[\omega'(r)+\omega'(u)\big]
 =\chi_{1/\nu}(X)-\chi_{1/\mu}(Y).
\end{equation}
Here are the two comparisons needed for the right side.

For fixed $y$, let $F(s)=y^s-y^{1-s}$. On $[0,1/2]$ we have $F''=(\log y)^2 F\ge0$. Thus the secant slopes from $0$ increase, so
\[
 \chi_s(y)=\frac{F(0)-F(s)}{s(1-y)}
\]
is nonincreasing for $0<s\le1/2$, with $\chi_{1/2}(y)=2$. For $s>1/2$, the identity $s\chi_s+(1-s)\chi_{1-s}=2$ gives $\chi_s\le2$.
Thus $\chi_{1/\nu}(Y)\ge \chi_{1/\mu}(Y)$ since $1/\nu<\min\{1/2,1/\mu\}$.

For $s\le1/2$, $\chi_s$ is also nonincreasing in $y$. Indeed
\[
 -s(1-y)^2\chi_s'(y)
 =s(y^{-(1-s)}-y^{1-s})-(1-s)(y^{-s}-y^s)\ge0
\]
by convexity of $a\mapsto y^{-a}-y^a$ on $[0,\infty)$ and its value zero at $a=0$.
Hence $\chi_{1/\nu}(X)\ge \chi_{1/\nu}(Y)$, proving the claim.

Suppose $c_k\le0$. Keep $z$ fixed and vary $x,r,u$ at speeds $1,-v,(c_k+v)/j$, where
\[
 v=\frac{kx^\mu+c_ku^\mu}{r^\mu-u^\mu},\qquad
 c_k+v=\frac{kx^\mu+c_kr^\mu}{r^\mu-u^\mu}.
\]
As $x>r$ and $k+c_k=n-R>0$, the second numerator is positive. Hence $0<c_k+v\le v$.
The speeds preserve~\eqref{eq active} and give
\[
 B'/p=kx^\mu-vr^\mu+(c_k+v)u^\mu=0 .
\]
By convexity of the high term, $j\ge1$ and $\omega'(u)<0$, the second derivative test now gives the contradiction
\begin{align*}
 0\ge KA''/q-B''/p
 &\ge k\omega'(x)+v^2\omega'(r)+(c_k+v)^2\omega'(u)/j\\
 &\ge k\omega'(x)+v^2[\omega'(r)+\omega'(u)]>0 .\qedhere
\end{align*}
\end{proof}

\begin{thm}\label{thm:star-mixed-complement}
Let $n\ge4$, $0<\alpha<1$, $p>2$, $2p-1<q<\infty$ and $(R-2)_+^{p-1}>n-1-R$, where $R=(n/2)^{1-\alpha}$.
For $1\le k\le n-3$ consider functions \eqref{eq star-values} whose low differences are
\[
 \underbrace{x,\ldots,x}_{k},\quad r,\quad
 \underbrace{u,\ldots,u}_{j},\qquad j=n-3-k .
\]
Their quotient under \eqref{eq budget} is
\begin{equation}\label{eq split-quotient}
 2^{\alpha-1}
 \frac{\big[\gamma^q+k(z+x)^q+(z+r)^q+j(z+u)^q\big]^{1/q}}
      {\big[z^p+kx^p+r^p+ju^p\big]^{1/p}} .
\end{equation}
The sharp constant $\C_{\alpha,S_n;p,q}$ is the largest of $\Gamma_{p,q}$ from \eqref{eq simplefamily} and the values of \eqref{eq split-quotient} obtained below. For each $k$ the only variable to be maximized over is $x$ in \textup{(i)} and $t$ in \textup{(ii)}.

\smallskip
\noindent\textup{(i)} If there is one distinct interior difference, take $z=1$, $0<x<1$ and $r=u$.
Use either of the following equations to determine $u$.
\begin{equation}\label{eq common}
 (j+1)u=1+c_kx,\qquad
 (j+1)u^\mu=1-kx^\mu
 \frac{k(1+x)^\nu+\theta\gamma^\nu}{k(1+x)^\nu-(1-\theta)\gamma^\nu} .
\end{equation}
Keep only $0<u<x$ with $(j+1)u\ge1+c_kx$.

\smallskip
\noindent\textup{(ii)} If there are two distinct interior differences, take $j\ge1$, $c_k>0$, $1<t<2$ and let
\[
 u=1-z,\qquad r=t-z,\qquad x=\frac{r+ju-z}{c_k}.
\]
Use the unique solution, if it exists, of
\begin{equation}\label{eq split-root}
 \frac{(t^\nu-1)(z^\mu+u^\mu)}{r^\mu-u^\mu}
 = k(z+x)^\nu+t^\nu+j+1+\theta\gamma^\nu
\end{equation}
on the interval $t/2<z<1$, $r<x<z$.

Up to positive scaling and leaf permutations, the reduced extremizers are precisely the functions in~\eqref{eq simplefamily} and~\eqref{eq split-quotient} attaining this largest value. All common additions are given by~\eqref{eq shift}.
\end{thm}

\begin{proof}
Lemma~\ref{lem 6-1} and Lemma~\ref{lem interior} give the stated patterns.
If all low leaves vanish we have \eqref{eq simplefamily}.
Otherwise use \eqref{eq mixobj} with $K=B/A$.

Suppose first that the interior differences are all equal.
In case of equality in \eqref{eq budget}, normalization to $z=1$ gives the first equation in \eqref{eq common}.
In case of strict inequality, vary $u,x,z$ separately before normalizing. The three derivatives give
\begin{align*}
 u^\mu&=K(z+u)^\nu,\\
 kx^\mu&=K[k(z+x)^\nu-(1-\theta)\gamma^\nu],\\
 z^\mu&=K[k(z+x)^\nu+(j+1)(z+u)^\nu+\theta\gamma^\nu].
\end{align*}
The bracket in the second equation is positive since $\gamma\le\theta z<z$.
Set $z=1$, solve the second equation for $K$ and substitute the first two into the third. This gives the second choice in \eqref{eq common}.

If there are two distinct interior differences $u<r$, normalize $z+u=1$ and let $t=z+r$.
Then $1<t<2z<2$ since $0<u<r<x<z$.
By \eqref{eq active}, $x=(r+ju-z)/c_k$.
First, $\omega(u)=\omega(r)=-\lambda$ gives
\[
 K=\frac{r^\mu-u^\mu}{t^\nu-1},\qquad \lambda=u^\mu-K.
\]
Next vary $z$ and $r$ at unit speed, keeping $x,u$ fixed. This preserves~\eqref{eq active}. The contribution of $r$ to the first variation is $\omega(r)=-\lambda$, so
\[
 z^\mu=K[k(z+x)^\nu+t^\nu+j+\theta\gamma^\nu]-\lambda.
\]
Adding $u^\mu=K+\lambda$ and substituting for $K$ gives~\eqref{eq split-root}.

It remains to prove uniqueness in~\eqref{eq split-root}.
For fixed $t$ the side conditions are linear in $z$.
Call the two sides $U(z),V(z)$. Since $z>u$ and $r'=u'=-1$,
\[
 \frac{U'}{U}>
 \frac{\mu(r^{\mu-1}-u^{\mu-1})}{r^\mu-u^\mu}
 =(\mu-1)\frac{\int_u^r y^{\mu-2}\,dy}{\int_u^r y^{\mu-1}\,dy}
 \ge\frac{\mu-1}{r}.
\]
Let $b=(R-1)/c_k$, so $(z+x)'=-b$ and $\gamma=[z-(1-\theta)(z+x)]_+$.
Hence
\[
 V'=\nu[-kb(z+x)^{\nu-1}+\theta(1+(1-\theta)b)\gamma^{\nu-1}].
\]
If $kb\ge1$, then $\theta(1+(1-\theta)b)\le\max\{1,b\}\le kb$, so $V'\le0$.
If $kb<1$, the same calculation gives $V'\le\nu(1-kb)z^{\nu-1}$. Here
\[
 kb\ge \frac{R-1}{n-1-R}>(R-2)^{1-\mu}
\]
by failure of the first condition in \eqref{eq simple-range}.
Since $1-e^{-a}\le a$, it follows that $1-kb<(\mu-1)\log(R-2)$.

Also $kb<1$ implies $c_k>R-1$. Hence
\[
 j=c_k+R-3<2c_k,\qquad ju=z+c_kx-r>c_kr ,
\]
so $r/u<2$. By $z+u=1$ and Bernoulli's inequality,
\[
 r\nu z^{\nu-1}=\frac ru\,\frac{\nu u/z}{(1+u/z)^\nu}<2 .
\]
Since $z+x>t>1$, we have $V\ge k+j+2=n-1>2\log(R-2)$. Consequently
\[
 r\frac{V'}{V}\le\frac{r\nu z^{\nu-1}(1-kb)}{V}
 <\frac{2(\mu-1)\log(R-2)}{n-1}<\mu-1<r\frac{U'}{U}.
\]
Thus $U/V$ is strictly increasing in both cases.

Each choice in \textup{(i)} or \textup{(ii)} satisfies~\eqref{eq budget}, so~\eqref{eq split-quotient} is its actual quotient. The functions $F_t$ realize~\eqref{eq simplefamily} directly.
Conversely an extremizer exists by Proposition~\ref{prop 2-1} and must occur in the list after reduction.
This proves attainment and the equality description, even though some parameter intervals are open.
\end{proof}

We finish the proof of the sharp estimates on $S_n$ by considering $q=\infty$ and $p>1$.

\begin{thm}\label{thm:star-to-infty}
Let $n\ge4$, $0<\alpha<1$, $1<p<\infty$, $q=\infty$ and $R=(n/2)^{1-\alpha}$.

\textup{(i)} If \eqref{eq:whole-graph} holds, then
\[
 \C_{\alpha,S_n;p,\infty}=
 \max\left\{1-2^{\alpha-1},\,
 (2^{\alpha-1}-n^{\alpha-1})\big[1+2^{p'}(n-2)^{1-p'}\big]^{1/p'}\right\}.
\]
The first entry corresponds to $F_0$ and the second to $F_{t_0}$.
Use the function for the larger entry, or both in case of equality.

\Needspace{11\baselineskip}
\textup{(ii)} If \eqref{eq:whole-graph} fails, let $\tau=1/(R-2)$ and, for $t\ge\tau$, let
\[
 r(t)=\frac{1+(n-1-R)t}{n-3},\qquad
 \varphi(t)=t^{p-1}+(n-2-R)r(t)^{p-1}.
\]
If $\varphi(\tau)\ge1$, let $t_*=\tau$. Otherwise let $t_*>\tau$ be the unique solution of $\varphi(t_*)=1$. Then
\[
 \C_{\alpha,S_n;p,\infty}=
 \frac{2^{\alpha-1}(1+t_*)}{[1+t_*^p+(n-3)r(t_*)^p]^{1/p}} .
\]
The extremizer has center $t_*$, one leaf of value $1+t_*$, one zero leaf and $n-3$ leaves of value $t_*-r(t_*)$.
Both lists are exhaustive up to positive multiples and permutations of leaves.
\end{thm}

\begin{proof}
Use Lemma~\ref{lem 6-1}. A high difference gives ratio at most $1-2^{\alpha-1}$, with equality only at a leaf indicator.
For a low difference let $w=(\sum_i t_i^p/(n-2))^{1/p}\le x$.
H\"older in \eqref{eq:star-differences} gives
\[
 Q\le (2^{\alpha-1}-n^{\alpha-1})(z+2w).
\]
Equality requires $x=w$ and all $t_i=w$.
By \eqref{eq scalar-derivative}, after scaling $z=1$ the bound divided by the denominator is maximal only at $w=t_0$.
Since $(n-2)t_0^p=2t_0$, its value is the second entry of \textup{(i)}.
Under \eqref{eq:whole-graph}, $F_{t_0}$ realizes this bound as shown after \eqref{eq simplefamily}.

Suppose \eqref{eq:whole-graph} fails, so $p>2$ and $0<\tau<t_0$.
Write $t=\max_i t_i$ and subtract $x-t$ from all values.
This cannot decrease the largest fall.
Replace the other $n-3$ differences by their average $u$. Their sum is fixed and their $p$-sum decreases strictly unless they were equal.
The largest fall is now
\[
 \min\{2^{\alpha-1}(z+t),Q\},\qquad
 Q-2^{\alpha-1}(z+t)=n^{\alpha-1}[(n-3)u-z-(n-1-R)t].
\]
If $Q<2^{\alpha-1}(z+t)$ and $u<t$, decrease $t$ and increase $u$ at fixed $t+(n-3)u$.
For a small change $Q$ increases and the denominator decreases.
If $Q>2^{\alpha-1}(z+t)$, then $u>0$ and reducing $u$ slightly leaves the fall unchanged while decreasing the denominator.
Thus either $u=t$ with $Q\le2^{\alpha-1}(z+t)$, or the two entries agree.

Scale to $z=1$.
In the first case $0\le t\le\tau$ and the ratio increases strictly up to $\tau$ by \eqref{eq scalar-derivative}.
In the second case $u=r(t)\le t$ with $t\ge\tau$.
For $\Psi_\infty(t)=1+t^p+(n-3)r(t)^p$ the ratio $\mathcal R_{p,\infty}(t)=2^{\alpha-1}(1+t)\Psi_\infty(t)^{-1/p}$ satisfies
\[
 \begin{aligned}
 2^{1-\alpha}\Psi_\infty(t)^{1+1/p} \mathcal R_{p,\infty}'(t)
 &=1-t^{p-1}+(n-3)r(t)^{p-1}[r(t)-(1+t)r'(t)]\\
 &=1-\varphi(t).
 \end{aligned}
\]
Since $R<n/2\le n-2$, $\varphi$ increases strictly to infinity, giving the unique maximum at $t_*$.
Finally $r(\tau)=\tau$, $\tau<t_0$ and $p>2$ give
\[
 \Psi_\infty(\tau)=1+(n-2)\tau^p<1+2\tau<(1+\tau)^p.
\]
Hence $\mathcal R_{p,\infty}(t_*)\ge\mathcal R_{p,\infty}(\tau)>2^{\alpha-1}>1-2^{\alpha-1}$. The largest difference must be a fall.
The low pair and whole graph tie at $t_*$, so raising the center and all leaves by a common positive constant strictly decreases the largest fall.
This proves necessity as well as attainment.
\end{proof}

\begin{thm}\label{thm:star-lipschitz}
For $n\ge4$ and $0<\alpha<1$,
\[
 \C_{\alpha,S_n;\infty,\infty}=\min\{2^\alpha,\,3(2^{\alpha-1}-n^{\alpha-1})\}.
\]
Normalize $\Var_\infty(f)=1$.
If $R\le3$, the only extremizer up to leaf permutations is $F_1$.
If $R>3$, equality holds exactly when $x=f_0\ge1$, the leaves take values in $[x-1,x+1]$, both endpoints occur, and $m_{\alpha,f}\le2^{\alpha-1}(2x-1)$.
\end{thm}

\begin{proof}
The function $F_1$ gives the displayed minimum on every low edge.
Both entries exceed $1-2^{\alpha-1}$, since
$2^{\alpha-1}-n^{\alpha-1}\ge2^{\alpha-1}(1-2^{\alpha-1})$.
Thus \eqref{equ 6-1} and \eqref{eq rise} force a fall from a center where a highest pair is maximizing.
Let $v=\max_i\xi_i$. For each fall one has
\[
 g_0-g_i\le 2^{\alpha-1}(v-\xi_i)\le2^\alpha,\qquad
 g_0-g_i\le 2^{\alpha-1}v-(n^\alpha-2^\alpha)x-n^{\alpha-1}\sum_j\xi_j .
\]
Keep one increment equal to $v$ and use $\xi_j\ge-\min\{x,1\}$ on the others.
The second bound becomes
\[
 (2^{\alpha-1}-n^{\alpha-1})(v+2\min\{x,1\})
 -(n^\alpha-2^\alpha)(x-1)_+
 \le 3(2^{\alpha-1}-n^{\alpha-1}).
\]
For $R\le3$ equality in this bound requires $v=x=1$ and all remaining increments $-1$.
For $R>3$ equality in the first bound requires $v=1$, $\xi_i=-1$ and the low pair to dominate the whole graph.
These conditions suffice by \eqref{equ 6-1}, since $2^{\alpha-1}(2x-1)>x-1$ for $x\ge1$.
\end{proof}

\section{Sharp constants on path graphs}\label{sec 7}
Let $P_n$ have vertices $1,\ldots,n$ in their natural order, with $n\ge2$. Its distance balls are the initial and terminal intervals of any length and the interior intervals of odd length. Throughout this section $0<\alpha<1$.

\begin{lem}\label{lem 7-1}
For each integer $1\le k<n$, let $f=\1_{[1,k]}$. Then
\[
 \widetilde M_{\alpha,P_n} f(i)=
 \begin{cases} k^\alpha,&i\le k,\\ k i^{\alpha-1},&i>k.\end{cases}
\]
In particular $\Var_p(f)=1$ for every $0<p\le\infty$. The nonzero drops of $\widetilde M_{\alpha,P_n}f$ are $k\vartheta_j$ for $k\le j<n$, where $\vartheta_j=j^{\alpha-1}-(j+1)^{\alpha-1}$ decreases strictly with $j$.
\end{lem}
\begin{proof}
A ball of size $\ell$ gives at most $\ell^{\alpha-1}\min(k,\ell)\le k^\alpha$, attained on $[1,k]$.
For $i>k$, a ball meeting $[1,k]$ in $a>0$ points also contains $k+1,\ldots,i$. Its average is at most
\[
 a(i-k+a)^{\alpha-1}\le ki^{\alpha-1},
 \qquad
 \frac{d}{da}\big[a(i-k+a)^{\alpha-1}\big]=(i-k+a)^{\alpha-2}(i-k+\alpha a)>0 .
\]
The interval $[1,i]$ gives equality. Strict decrease of $\vartheta_j$ follows from strict convexity of $x^{\alpha-1}$.
\end{proof}

We use the decomposition into peaks and valleys of Carneiro and Madrid~\cite[proof of Theorem~2]{CMfrac}, taking account of which intervals are balls on a finite path.
For an interval $J$ let
\[
 \Var_1^-(f;J)=\sum_{i,i+1\in J}(f_i-f_{i+1})_+,\qquad
 \Var_1^+(f;J)=\sum_{i,i+1\in J}(f_{i+1}-f_i)_+.
\]
Their sum on $P_n$ is $\Var_1(f)$.

\begin{lem}\label{lem 7-2}
For every nonnegative $f$ on $P_n$, $n\ge2$, $0<\alpha<1$, and $g=\widetilde M_{\alpha,P_n}f$,
\[
 \Var_1^\pm(g;P_n)\le A_\alpha(n)\Var_1^\pm(f;P_n).
\]
\end{lem}
\begin{proof}
Take $I=[a_0,a]\subsetneq J=[a_0,b]$ of lengths $k,L$. Splitting the sum over $J$ gives
\begin{align*}
 &k^{\alpha-1}\sum_{u\in I} f_u-L^{\alpha-1}\sum_{v\in J}f_v\\
 &\quad=(k^\alpha-kL^{\alpha-1})
 \left(\frac1k\sum_{u\in I}f_u-\frac1{L-k}\sum_{v\in J\setminus I}f_v\right)
 -\frac{L^\alpha-k^\alpha}{L-k}\sum_{v\in J\setminus I}f_v\\
 &\quad\le(k^\alpha-kL^{\alpha-1})\Var_1^-(f;J).
\end{align*}
Indeed the last sum has nonpositive coefficient, and the difference of means is the average of $f_u-f_v$ over $u\in I$, $v\in J\setminus I$. Since $u<v$, each such difference is at most $\Var_1^-(f;J)$ by telescoping.

Combine consecutive equal values of $g$ into plateaus. A descending run starts at the right end $a$ of a peak plateau and ends at the left end $b$ of the next valley plateau (or at the last plateau if there is no subsequent rise). These drops $g(a)-g(b)$ sum to $\Var_1^-(g;P_n)$.

A maximizing ball $I$ at $a$ misses $a+1$ and cannot extend past the left edge of the peak plateau, since all its vertices have maximal value at least $g(a)$. Hence $I=[a_0,a]$ starts on that plateau.
Take $J=[a_0,b]$ if this is a ball, and otherwise take $J=[a_0,b+1]$. The latter enlargement turns an even interior interval into a ball. Using $I$ at $a$ and $J$ at $b$ gives
\[
 0<g(a)-g(b)\le(k^\alpha-k|J|^{\alpha-1})\Var_1^-(f;J)
                   \le A_\alpha(n)\Var_1^-(f;J).
\]
The next descending run starts on a new peak, whose first vertex is at least $b+1$ because there is a rise after the present valley. Its comparison interval therefore starts at or after $b+1$, while the present one ends no later than $b+1$. They can share a vertex but no edge, so each descending edge of $f$ is counted at most once. Summation gives the descending estimate. Reflect the path for the ascending estimate.
\end{proof}

\begin{thm}\label{thm 7-1}
On $P_n$, $n\ge2$, $0<\alpha<1$ and $0<p\le1$,
\[
 \C_{\alpha,P_n;p,1}=A_\alpha(n)=\max_{1\le k<n}(k^\alpha-kn^{\alpha-1}).
\]
All extremizers are $t\1_{[1,k]}$ and their reflections, where $t>0$ and $k$ maximizes the displayed expression. The maximizing lengths are exactly those satisfying
\[
 (k+1)^\alpha-k^\alpha\le n^{\alpha-1}\le k^\alpha-(k-1)^\alpha .
\]
There is one such length or there are two consecutive ones.
\end{thm}
\begin{proof}
Lemma~\ref{lem 7-2} gives $\Var_1(g)\le A_\alpha(n)\Var_1(f)\le A_\alpha(n)\Var_p(f)$. The step in Lemma~\ref{lem 7-1} gives
$\Var_1(g)=k\sum_{j=k}^{n-1}\vartheta_j=k^\alpha-kn^{\alpha-1}$.

Suppose $g$ is not monotone. Each descending comparison interval $J$ in Lemma~\ref{lem 7-2} is then proper. Indeed, $J=P_n$ would force $a_0=1$. The interval $[1,b]$ is already a ball, so $b=n$ and the run descends from the first plateau to the end, which would make $g$ nonincreasing. On a descending run of positive drop we have $\Var_1^-(f;J)>0$ and
\[
 k^\alpha-k|J|^{\alpha-1}<k^\alpha-kn^{\alpha-1}\le A_\alpha(n).
\]
At least one run is therefore strict in the sum for $\Var_1(g)$.

At equality $g$ is monotone, so $\Var_1(g)=\osc g>0$.
Write $a=\min f$, $h=f-a$ and choose a ball $I$ of size $k$ giving $\max g$.
It is proper since $\max g>\min g\ge m_{\alpha,f}$. Subtracting the whole-graph average from the value on $I$~gives
\begin{align*}
 \osc g&\le (k^\alpha-n^\alpha)a+
          (k^{\alpha-1}-n^{\alpha-1})\sum_{v\in I}h(v)-n^{\alpha-1}\sum_{v\in V\setminus I}h(v)\\
 &\le (k^\alpha-kn^{\alpha-1})\osc f
 \le A_\alpha(n)\Var_1(f)\le A_\alpha(n)\Var_p(f).
\end{align*}
The coefficient of $a$ is strictly negative, that of $\sum_{v\in I}h(v)$ is positive, and that of the outside sum is negative. Equality forces $a=0$, $h=\osc f$ throughout $I$, and $h=0$ off $I$. It also forces $k$ optimal and $\Var_1(f)=\osc f$. A two-valued function on a path gains $\osc f$ in variation at each change of value, so there must be exactly one change. Thus $I$ is an initial or a terminal interval. Such functions have $\Var_1(f)=\Var_p(f)$ for every $p>0$.

Strict concavity of $x^\alpha-xn^{\alpha-1}$ on $[0,n]$ implies that the differences
\[
 (k+1)^\alpha-k^\alpha-n^{\alpha-1}
\]
decrease strictly. A maximizing length has nonnegative difference on its left and nonpositive difference on its right. This gives the stated inequalities, with a tie possible only at consecutive lengths.
\end{proof}

We next estimate the largest edge difference on $P_n$.

Recall that $\vartheta_k=k^{-\beta}-(k+1)^{-\beta}$, where $\beta=1-\alpha$.
For $1\le k<n$ define
\[
 Y_p(k)=
 \begin{cases}
 k,&0<p\le1,\\
 \big(\sum_{j=1}^k j^{p'}\big)^{1/p'},&1<p\le\infty .
 \end{cases}
\]

\Needspace{10\baselineskip}
Two comparisons on intervals will also be useful for finite $q$ below.

\begin{lem}\label{lem interval}
Let $n\ge2$, $0<\alpha<1$, $0<p\le\infty$, $f\ge0$ on $P_n$, $g=\widetilde M_{\alpha,P_n}f$ and $g_i>g_{i+1}$.
A maximizing ball at $i$ is of the form $I=[a,i]$ with $k=i-a+1$.
If~$a=1$ or $i+1=n$, then
\begin{equation}\label{eq endpoint}
 g_i-g_{i+1}\le
 \vartheta_k\sum_{j=1}^k j(f_{a+j-1}-f_{a+j})
 -[(k+1)^\alpha-k^\alpha]f_{i+1}
 \le\vartheta_kY_p(k)\Var_p(f).
\end{equation}
For $a>1$ the interval $[a,i]$ is interior, so $k$ is odd. The following estimate holds also when $i+1=n$. With
$X_r(k)=\|(2j-k)_{j=0}^{k}\|_r$ and $1/r=(1-1/p)_+$, one has
\begin{equation}\label{eq interior}
 g_i-g_{i+1}\le\tfrac12(\vartheta_k+\vartheta_{k+1}) X_r(k)\Var_p(f).
\end{equation}
\end{lem}
\begin{proof}
Since $g_i>g_{i+1}$, the maximizing ball at $i$ omits $i+1$ and ends at $i$. In the first case $[a,i+1]$ is a ball. Comparing these two averages gives
\begin{align*}
 g_i-g_{i+1}
 &\le\vartheta_k\sum_{j=a}^i f_j-(k+1)^{\alpha-1}f_{i+1}\\
 &=\vartheta_k\sum_{j=a}^i(f_j-f_{i+1})-[(k+1)^\alpha-k^\alpha]f_{i+1}.
\end{align*}
On expanding each $f_j-f_{i+1}$, the edge from $a+j-1$ to $a+j$ occurs $j$ times for $1\le j\le k$.
H\"older, or $\Var_1(f)\le\Var_p(f)$ for $p\le1$, gives \eqref{eq endpoint}.

If $a>1$, enlarge $I$ by one radius to $[a-1,i+1]$.
The difference of the two averages equals
\begin{align}
 &\frac{\vartheta_k+\vartheta_{k+1}}2
 \sum_{j=0}^k(2j-k)(f_{a+j-1}-f_{a+j})
 -\frac{(k+2)^\alpha-k^\alpha}{2}(f_{a-1}+f_{i+1}).\label{eq interior-exact}
\end{align}
Indeed the sum telescopes to $2\sum_{j=a}^i f_j-k(f_{a-1}+f_{i+1})$.
Dropping the last nonpositive term gives \eqref{eq interior}.
\end{proof}

\Needspace{9\baselineskip}
\begin{thm}\label{thm 7-2}
Let $n\ge2$, $0<\alpha<1$, $0<p\le3/2$. Then
\begin{equation}\label{eq path-max}
 \C_{\alpha,P_n;p,\infty}=\max_{1\le k<n}\vartheta_kY_p(k).
\end{equation}
Up to positive multiples and reflection, the extremizers for each maximizing length $k$ vanish for $i>k$ and satisfy
\[
 f_i=
 \begin{cases}
 1,&0<p\le1,\\
 \displaystyle\sum_{j=i}^k j^{p'-1},&1<p\le3/2
 \end{cases}
 \qquad (1\le i\le k).
\]
\end{thm}
\begin{proof}
After reflection consider a drop to the right.
The first estimate of Lemma~\ref{lem interval} gives the desired upper bound for an initial ball.
For an interior ball and $p\le1$ we have $X_\infty(k)=k$ and $\vartheta_{k+1}<\vartheta_k$, so \eqref{eq interior} is strict relative to \eqref{eq path-max}.

For $1<p\le3/2$ write $r=p'\ge3$.
Group the odd and even weights by writing
\[
 Z_-=\|(j-1)_{j=1,3,\ldots,k}\|_r,\quad Z_+=\|(j+1)_{j=1,3,\ldots,k}\|_r,\quad
 Z_0=\|(j)_{j=1,3,\ldots,k}\|_r .
\]
Then $Z_-<Z_0$ and $Z_-+Z_+\ge2Z_0$ by Minkowski, and
\[
 X_r(k)=2^{1/r}Z_0,\quad
 Y_p(k)=(Z_-^r+Z_0^r)^{1/r},\qquad Y_p(k+1)=(Z_+^r+Z_0^r)^{1/r}.
\]
We claim
\begin{equation}\label{eq harmonic}
 \frac{X_r(k)}2\left(\frac1{Y_p(k)}+\frac1{Y_p(k+1)}\right)<1 .
\end{equation}
Indeed $F_r(t)=[2/(1+t^r)]^{1/r}$ decreases in $t$ and is nonincreasing in $r$ by the power mean inequality.
With $u=1-Z_-/Z_0>0$ we have
\[
 F_r(Z_-/Z_0)+F_r(Z_+/Z_0)\le F_3(1-u)+F_3(1+u)<2 .
\]
For the strict step, $|F_3'(t)|=2^{1/3}(t^{3/2}+t^{-3/2})^{-4/3}$ for $t>0$.
It is unchanged by $t\mapsto1/t$ and decreases for $t>1$.
Since $1+u<1/(1-u)$ for $0<u<1$, we have $|F_3'(1-u)|<|F_3'(1+u)|$. The sum therefore decreases from two, with the endpoint included by continuity.
This proves \eqref{eq harmonic}.
Multiplying by the larger of $\vartheta_kY_p(k)$ and $\vartheta_{k+1}Y_p(k+1)$ shows that \eqref{eq interior} cannot give equality.

It remains to analyze \eqref{eq endpoint} for $a=1$.
Equality requires $f_{k+1}=0$, no variation after $k+1$, and equality in the weighted sum.
For $p\le1$ only the last weight is maximal, so the only change is on edge $k$.
For $p>1$, H\"older forces $f_j-f_{j+1}$ proportional to $j^{p'-1}$ for $1\le j\le k$.
Conversely, for each listed function the maximal value at $k+1$ is the average on $[1,k+1]$.
Indeed, since $f$ is nonincreasing, each term added on the left is at least the current mean. Both the mean and the factor $|I|^\alpha$ then increase weakly. Removing zeros to the right of $k+1$ cannot decrease the fractional average either.
Using $[1,k]$ at $k$ thus gives the opposite inequality in the first step of~\eqref{eq endpoint}. The weighted sum is sharp by the prescribed differences.
\end{proof}

\begin{rem}\label{rem optimal length}
For $p\le1$ the integer maximum in \eqref{eq path-max} needs at most two evaluations.
The function $w(x)=x(x^{-\beta}-(x+1)^{-\beta})$ increases up to $x=z/(1-z)$ and decreases thereafter, where $z$ is the unique solution of
\[
 z^\beta(1-\beta z)=1-\beta,\qquad 0<z<1/(1+\beta).
\]
Indeed $x^\beta w'(x)=1-\beta-v^\beta(1-\beta v)$ for $v=x/(x+1)$.
The subtracted function increases up to $1/(1+\beta)$ and then decreases to $1-\beta$ at one.
Restrict the turning point to $[1,n-1]$ and compare the two neighboring integers.
In particular for $n\ge3$, length one is optimal exactly when
$3\cdot2^{\alpha-1}-2\cdot3^{\alpha-1}\le1$, by comparing $w(1)$ and $w(2)$.
\end{rem}

The preceding interval estimates also give the sharp constant for large finite $q$.

\begin{thm}\label{thm path finite}
Let $n\ge2$, $0<\alpha<1$, $0<p\le1$ and $4n\log n\le q<\infty$.
Then
\begin{equation}\label{eq path finite}
 \C_{\alpha,P_n;p,q}
 =\max_{1\le j<n} j\left(\sum_{i=j}^{n-1}\vartheta_i^q\right)^{1/q}.
\end{equation}
The extremizers are precisely the positive multiples of $\mathbf 1_{[1,j]}$ and their reflections for maximizing $j$.
\end{thm}

\begin{proof}
Lemma~\ref{lem 7-1} gives the lower bound.
For $n=2$ there is just one edge, so Theorem~\ref{thm 7-1} applies for every $q$. Let $n\ge3$ and $g=\widetilde M_{\alpha,P_n}f$.
Take an extremizer with $\Var_1(f)=1$, and let $W=\max_{j<n}j\vartheta_j$.
Since $\Var_p(f)\ge1$ and the right side of \eqref{eq path finite} is at least $W$, some edge, after reflection, satisfies
\begin{equation}\label{eq pathbig}
 g_k-g_{k+1}>(1-1/(4n))W .
\end{equation}
Otherwise $\Var_q(g)^q\le(n-1)e^{-q/(4n)}W^q<W^q$.
For $j\le x\le j+1$,
\[
 (x+1)^{-1-\beta}
 =x^{-1-\beta}\left(\frac{x}{x+1}\right)^{1+\beta}
 \le x^{-1-\beta}\frac{j+1}{j+2}.
\]
Integration gives $\vartheta_{j+1}/\vartheta_j\le(j+1)/(j+2)$. Since $X_\infty(j)=j$ and $j\vartheta_j\le W$, \eqref{eq interior} bounds the drop for an interior ball of length $j\le n-2$ by $(1-1/(2n))W$, so the maximizing ball at $k$ is $[1,k]$.

Let $m=\min f$ and $d_i=f_i-f_{i+1}$. Since $\sum_i|d_i|=1$, estimates~\eqref{eq endpoint} and~\eqref{eq pathbig} with $k\vartheta_k\le W$ give
\[
 \sum_{i\le k}(k-i)|d_i|+2\sum_{i\le k}i(-d_i)_+
 +k\sum_{i>k}|d_i|=k-\sum_{i\le k}i d_i<\frac{k}{4n}.
\]
In particular $\sum_{i>k}|d_i|<1/(4n)$. For $j\le k$ the left side dominates
\[
 1-(f_j-f_{k+1})=\sum_{i<j}|d_i|+2\sum_{i=j}^k(-d_i)_++\sum_{i>k}|d_i|.
\]
Hence $f_j>f_{k+1}+3/4$ for $j\le k$, so the minimum occurs after $k$ and $f_i\le m+1/(4n)$ for $i>k$.

If $k\ge2$, then $\alpha>1/4$. Indeed, by integration and concavity in $\beta$, respectively,
\[
 k\vartheta_k=\beta k\int_{1/(k+1)}^{1/k}t^{-\alpha}\,dt
 \le\beta(k+1)^{\alpha-1},\qquad \vartheta_1=1-2^{-\beta}\ge\beta/2.
\]
For $\alpha\le1/4$ this gives $k\vartheta_k/W\le2/3^{3/4}<11/12\le1-1/(4n)$, contrary to~\eqref{eq pathbig}.

A ball disjoint from $[1,k]$ gives at most $n^\alpha(m+1/(4n))$, whereas $V$ gives more than $n^\alpha m+(3/4)n^{\alpha-1}$. Any interval meeting $[1,k]$ can be extended to the left endpoint without decreasing its fractional average. For $k=1$ there is nothing to add. For $k\ge2$, if the current length and sum are $\ell$ and $S$, each added value $v$ satisfies
\[
 v>m+3/4>\beta(m+1)\ge\beta S/\ell\ge S[(1+1/\ell)^\beta-1],
\]
by $\osc(f)\le1$ and concavity. Thus $(S+v)/(\ell+1)^\beta\ge S/\ell^\beta$. Only the final interval needs to be a ball.

Consequently $g_i$ is the maximum of the fractional averages on $[1,\ell]$ for $\ell\ge i$.
This is nonincreasing, and a strict drop requires $[1,i]$ at $i$.
Using the positive parts of $d_i$ in~\eqref{eq endpoint}, Minkowski gives
\[
 \Var_q(g)\le
 \left\|\left(\vartheta_i\sum_{j\le i} j(d_j)_+\right)_{i=1}^{n-1}\right\|_q
 \le\sum_{j=1}^{n-1}(d_j)_+\,j\left(\sum_{i=j}^{n-1}\vartheta_i^q\right)^{1/q}.
\]
Since $\sum_j(d_j)_+\le\Var_1(f)\le\Var_p(f)$, this proves \eqref{eq path finite}.
At equality $f$ is nonincreasing. Two positive $d_j$ would give nonproportional vectors in Minkowski, impossible since $q>1$.
For the single positive $d_j$, equality in \eqref{eq endpoint} forces $f_{j+1}=0$.
This gives precisely the stated functions.
\end{proof}

\Needspace{11\baselineskip}
Finally we treat $p=q=\infty$.

\begin{thm}\label{thm path inf}
Let $n\ge2$ and $0<\alpha<1$. For $n\ge4$,
\[
 \C_{\alpha,P_n;\infty,\infty}
 =\max\left\{1-3^{\alpha-1},\,
     \frac{n(n-1)}2[(n-1)^{\alpha-1}-n^{\alpha-1}]\right\}.
\]
For $\Var_\infty(f)=1$, up to reflection the second entry corresponds to $f_i=n-i$.
The first corresponds to the functions for which some $2\le i\le n-2$ satisfies
\[
 f_{i-1}=f_{i+1}=0,\qquad f_i=1,\qquad
 \sum_{j\in B}f_j\le (|B|/3)^{1-\alpha}
 \quad(B\in\mathcal B(P_n),\ i+1\in B).
\]
Use the family for the larger entry, or both at a tie.
For $n=2,3$ only the second entry and its family apply.
\end{thm}
\begin{proof}
Normalize $\Var_\infty(f)=1$ and, after reflection, consider a drop $g_i>g_{i+1}$. Use the interval $[a,i]$ in Lemma~\ref{lem interval}.
The endpoint estimate \eqref{eq endpoint} gives at length $k$
\[
 w_k=\tfrac12 k(k+1)\vartheta_k
 =\tfrac{\beta}{2}\, k(k+1)\int_{1/(k+1)}^{1/k}t^{-\alpha}\,dt .
\]
This is $\beta/2$ times the mean of $t^{-\alpha}$ over successive intervals moving to the left. Thus $w_k$ increases strictly. Equality at $w_{n-1}$ forces $f_n=0$ and all consecutive decreases to equal one. Conversely, for $f_i=n-i$ the average at $n$ is largest on $[1,n]$ by monotonicity. Using $[1,n-1]$ at $n-1$ gives the required drop.

It remains to treat $a>1$ and $i+1<n$, since for $i+1=n$ and $a>1$ we have $w_k<w_{n-1}$. If $k=1$, \eqref{eq interior-exact} gives at most $1-3^{-\beta}$, with equality only if $f_i=1$, $f_{i-1}=f_{i+1}=0$ and $g_{i+1}=3^{-\beta}$. Since $[i-1,i+1]$ gives $3^{-\beta}$, the last condition is precisely the stated ball inequality. Conversely these conditions give a drop of at least $1-3^{-\beta}$. They hold for $\delta_i$ since every ball through $i,i+1$ has at least three vertices.

For all remaining balls, $k\ge3$ is odd and $k+2\le n-1$. Let $m=k+1$. Since $X_1(k)=m^2/2$, \eqref{eq interior} bounds the drop by
\[
 \frac{m^2}{4}[(m-1)^{-\beta}-(m+1)^{-\beta}]
 \le\frac{\beta}{2}\frac{m^2}{m^2-1}(m^2-1)^{\alpha/2}.
\]
Here we applied concavity of $s^{(1+\beta)/2}$ to $s=x^{-2}$, whose mean on $[m-1,m+1]$ is $1/(m^2-1)$. Jensen's inequality for $t^{-\alpha}$ on $[1/3,1]$ and $[1/(m+2),1/(m+1)]$ gives
\[
 1-3^{-\beta}\ge\frac{2\beta}{3}(3/2)^\alpha,\qquad
 w_{m+1}\ge\frac{\beta}{2}
 \left(\frac{2(m+1)(m+2)}{2m+3}\right)^\alpha.
\]

If $\alpha\le 2/(2m+1)$, then $(2m/3)^\alpha\le5/4\le\tfrac43(1-m^{-2})$. Indeed, $(2m/3)^2\le(5/4)^{2m+1}$ holds at $m=4$ and persists by induction since $(m+1)/m\le5/4$. Using $(m^2-1)^{\alpha/2}<m^\alpha$ gives a strict bound by $1-3^{-\beta}$.

If $\alpha\ge 2/(2m+1)$, then $1/\alpha-1/2\le m$. Bernoulli's inequality gives $(1-m^{-2})^m\ge 1-1/m$, so
\[
 \frac{\sqrt{m^2-1}}m
 \left(\frac{m^2}{m^2-1}\right)^{1/\alpha}
 =(1-m^{-2})^{1/2-1/\alpha}
 \le\frac{m}{m-1}<\frac{2(m+1)(m+2)}{m(2m+3)} .
\]
The strict inequality reduces to $m^2-2m-4>0$ for $m\ge4$.
Raising to the power $\alpha$ and multiplying by $\beta m^\alpha/2$ gives a strict bound by $w_{m+1}\le w_{n-1}$.
This proves the theorem.
\end{proof}

\Needspace{6\baselineskip}
\hypersetup{urlcolor=black}

\end{document}